\documentclass[11pt,letterpaper]{article}
\usepackage[letterpaper,margin=1.05in,headheight=14pt,headsep=16pt,footskip=28pt]{geometry}
\usepackage{amsmath,amssymb,amsthm,booktabs,array,microtype,fancyhdr}
\usepackage[unicode,hidelinks]{hyperref}
\hypersetup{pdftitle={Bounds for the Real Sum-Product Exponent},pdfauthor={Xingde Jia and Jian Shen}}
\allowdisplaybreaks[2]
\newtheorem{theorem}{Theorem}
\newtheorem{lemma}[theorem]{Lemma}
\newtheorem{proposition}[theorem]{Proposition}

\numberwithin{equation}{section}
\newcommand{\R}{\mathbb R}
\newcommand{\Z}{\mathbb Z}
\newcommand{\C}{\mathbb C}
\newcommand{\Q}{\mathbb Q}
\newcommand{\E}{\mathbb E}
\newcommand{\Prob}{\mathbb P}
\newcommand{\al}{\alpha_{\R}}
\newcommand{\one}{\mathbf 1}
\newcommand{\av}[1]{\langle #1\rangle}
\newcommand{\wt}{\widetilde}
\newcommand{\Ex}{E_\times}
\newcommand{\Norm}{\operatorname{N}}
\newcommand{\disc}{\operatorname{disc}}
\newcommand{\ord}{\operatorname{ord}}
\newcommand{\Var}{\operatorname{Var}}

\newcommand{\cP}{\mathcal P}
\newcommand{\cS}{\mathcal S}
\newcommand{\cL}{\mathcal L}

\newcommand{\cA}{\mathcal A}
\newcommand{\cZ}{\mathcal Z}
\newcommand{\cO}{\mathcal O}
\newcommand{\cD}{\mathcal D}
\newcommand{\ba}{\mathfrak a}
\newcommand{\bj}{\mathbf j}
\newcommand{\bfz}{\mathbf z}
\newcommand{\eps}{\varepsilon}
\newcommand{\arx}[1]{\href{https://arxiv.org/abs/#1}{arXiv:#1}}

\newcommand{\hot}{h_{\rm av}}
\title{\bfseries Bounds for the Real Sum--Product Exponent}
\author{Xingde Jia and Jian Shen\\[0.4em]
Department of Mathematics\\
Texas State University\\
San Marcos, TX 78666}
\date{}
\begin{document}
\maketitle
\begin{abstract}
For a finite set $A$ of real numbers, let $M(A)=\max\{|A+A|,|AA|\}$.
We prove that the lower limit of $\log M(A)/\log|A|$, minimized at each cardinality, lies strictly between $1.338794$ and $1.897789$.
For the lower bound, we use a third-moment estimate for additive convolution and keep track of both the number of slopes and the number of points on a slope when adding points on nearby rays.
For the upper bound, we use a family of number fields constructed by Yu. We count the exceptional pairs for sums and products separately. A random displacement at each complex place permits an angular integral even though both inputs use the same translation.
\end{abstract}

\section{Introduction}\label{intro}
How small can the sumset and the product set of a finite set of real numbers be simultaneously? For $A\subset\R$, write
\[
 A+A=\{a+b:a,b\in A\},\qquad AA=\{ab:a,b\in A\}.
\]
Equal summands and equal factors are allowed. Put $M(A)=\max\{|A+A|,|AA|\}$ and
\[
 \al=\liminf_{N\to\infty}\ \min_{\substack{A\subset\R\\|A|=N}}
                         \frac{\log M(A)}{\log N}.
\]
All logarithms are natural unless the base is specified.

\begin{theorem}\label{main}
The real sum--product exponent satisfies
\[
 1.338794<\al<1.897789.
\]
\end{theorem}

In particular, $M(A)>|A|^{1.338794}$ for every sufficiently large finite real set. For the other direction we obtain arbitrarily large sets of positive real algebraic integers satisfying
\[
 2|A+A|+|A-A|+|AA|<|A|^{1.897789},
 \qquad A-A=\{a-b:a,b\in A\}.
\]
Thus the construction controls differences as well.

Erd\H{o}s and Szemer\'edi \cite{ES} conjectured that for every $\eps>0$ a finite set $A$ of integers satisfies $M(A)\gg_\eps |A|^{2-\eps}$. The analogous assertion for the reals would give $\al=2$. Bloom, Sawin, Schildkraut and Zhelezov \cite{BSSZ} disproved this assertion by constructing sets of algebraic integers in number fields of increasing degree. The distinction between the two ambient rings is important here.

Solymosi \cite{Sol} proved the lower exponent $4/3$ by adding points on consecutive rays through the origin. Konyagin and Shkredov \cite{KS} used groups of nearby rays to go beyond $4/3$. Rudnev and Stevens \cite{RS}, Bloom \cite{Bloom} and Cushman \cite{Cushman} obtained further improvements. Zhang, Wang and Zeng \cite[Theorem 1.1]{ZWZ} proved
\[
 |AA|^{204}|A+A|^{301}\gtrsim |A|^{675},
 \qquad\text{giving}\qquad \al\ge 135/101= 1.336633\ldots\,.
\]
Here and below $\lesssim$ and $\gtrsim$ in the lower-bound argument allow a fixed power of the logarithm of the size parameter in addition to an absolute constant. The symbol $\ll$ allows only a constant.

We use Shakan's decomposition \cite[Theorem 1.10]{Shakan} to pass from an additive estimate on one large subset to a multiplicative estimate on another. The additive estimate improves the power $29/17$ of Zhang, Wang and Zeng \cite[Lemma 5.1]{ZWZ} in a bound for third moments. For the multiplicative estimate, consider an equality of two vector sums, each using two different rays. A ray common to the two representations gives a difference of two points with the same projection. When the designated ray occurs only once, its projection gives many representations of a nonzero sum. Keeping these two counts separate yields information about a second level of slopes. We then use the distribution over all levels to improve the estimate at the starting level.

On the construction side, Zhang, Zeng and Wang \cite{ZZW} obtained the upper exponent $1.95835$ using ideals with restricted prime factors. Yu \cite[Theorems 1.2 and 2.1]{Yu} obtained $1.898969$ using prescribed orders at distinguished prime ideals. The table maintained by Tao and contributors \cite[item 84b]{Table} also describes earlier averaging over units by Iqbal and reports a bound $1.898942$ by Tiruviluamala, marked as awaiting independent replay. Our construction uses Yu's fields and signed variations of the orders. The new counting step uses two different tests on a pair of inputs. One test involves the midpoint of the logarithms of the two absolute values. The other involves the angle between two complex numbers. Each test allows a direct count of the outputs in one range and a count of the input pairs in the other.

The proof is computer-assisted. The finite checks concern algebraic inequalities in the lower estimate and explicit numerical bounds in the upper construction. Appendix~\ref{verify} specifies the checks, their error bounds and how to reproduce them. The proof of the estimates for arbitrary finite sets and the passage to large degrees are analytic.

Section~\ref{add} derives the additive estimate by using two different powers of a level size. Section~\ref{levels} selects a single positive set on which the required level statistics are preserved. Section~\ref{blocks} counts the two types of representations and relates two levels. Section~\ref{median} estimates the median size of an intersection of popular products. Section~\ref{finishlow} uses this median in a finite iteration. Sections~\ref{fields} and~\ref{lattice} describe the arithmetic construction and average over logarithms of units. Section~\ref{smooth} justifies the angular integration. Section~\ref{counts} compares the input and output counts at one translation. The appendices give the numerical data and estimates.

\section{A Third Moment from a Small Sumset}\label{add}
Let $U$ be a nonempty finite subset of an abelian group and $n=|U|$. In this section integrate using counting measure divided by $n$, even when the set being integrated is smaller than $U$. Identify a set with its indicator. Write
\[
 |B|_n=\int B,\qquad \wt B(x)=B(-x),\qquad
 f*g(t)=\int f(x)g(t-x)\,dx,\qquad r_B=B*\wt B .
\]
Norms use the same measure. Put $K=|U+U|_n$ and let $\kappa$ be the least constant such that
\[
 \|U*T\|_3^3\le\kappa |T|_n^2
\]
for every nonempty finite set $T$. This normalization is convenient for the control estimates of Bloom \cite{Bloom}. In particular $\kappa\le1$ by bounding the convolution by $\min(1,|T|_n)$ and using its first moment.

\begin{theorem}\label{control}
For the control constant $\kappa$ defined above,
\[
 1\lesssim K^{\beta_*}\kappa,\qquad
 \beta_*=\frac{49529653-2392\sqrt{18985}}{28911603}.
\]
\end{theorem}

Zhi \cite[Theorem 1.2]{Zhi} gives the power $29/17$ without a logarithmic loss in an abelian group. We allow a logarithmic loss to reduce the power. The proof uses popular sums as in Bloom \cite{Bloom}, Cushman \cite{Cushman}, Zhang, Wang and Zeng \cite{ZWZ} and Zhi \cite{Zhi}. A count with two opposite shifts will be used twice. The two uses lead to different exponents of the level size.

For $B\subset U$ and $t=|T|_n$ we have
\begin{equation}\label{controlnorm}
 \|B*T\|_1\le t,\qquad \|B*T\|_3^3\le\kappa t^2,\qquad
 \|B*T\|_2^2\le\kappa^{1/2}t^{3/2}.
\end{equation}
The last assertion follows by interpolation. The same estimates hold for $\wt B$ by reflection. In particular $\int r_B^3\le\kappa$. A dyadic level of a nonnegative function is a set on which its values lie in $[s,2s)$ for a prescribed power of two $s$. The counting functions that we split have a polynomial ratio between their largest and smallest positive values, so there are $O(\log(2n))$ levels.

\subsection{Opposite shifts}
Fix $B\subset U$. Call $(D,\delta)$ admissible if $D$ is a finite nonempty symmetric set, $\delta>0$ and $\delta D\le r_B$. Write $d=|D|_n$ and $g_D=B*D$. For sets $T,T'$ of normalized sizes $t,t'$ define
\[
 W(T,T')=\iiint D(z)B(b)B(c)T(b-z)T'(c+z)\,db\,dc\,dz,\qquad
 M=W(T,T')/d .
\]
We may assume $M>0$. We will sometimes extend $W$ by linearity to nonnegative functions.

\begin{lemma}\label{master}
Suppose two estimates, indexed by $i=1,2$, hold for every admissible pair and every set of normalized size $u>0$ on which $g_D\ge\lambda>0$. Write these estimates as
\[
 \lambda u^{z_i}\lesssim C_i K^{a_i}\kappa^{b_i}d^{c_i}\delta^{-e_i}.
\]
If $z_1+z_2=1$ and $\xi=3c_2-2+e_2$ satisfies $0\le\xi\le\min(1/2,c_2)$, then
\begin{equation}\label{masterineq}
 \delta^{1+e_1}d^{2-c_1} M^{3-2\xi}
 \lesssim C_1C_2 K^{1-\xi+a_1+a_2}
       \kappa^{1/2+b_1+b_2+c_2-\xi}(tt')^{3/4}.
\end{equation}
\end{lemma}
\begin{proof}
The sum $b+c$ is unchanged by the two shifts. Choose a level $S$ of $B*B$ of height $\theta$ carrying $\gtrsim Md$ in $W$. The contribution is at most $2d\theta |S|_n\le2d\theta K$, so $\theta\gtrsim M/K$. Put
\[
 L(x,y)=\int D(z)B(x+z)B(y-z)\,dz .
\]
Cauchy--Schwarz on the pairs with $x+y\in S$ gives $d^2M^2\lesssim I Q$, where
\[
 I=\iint S(x+y)T(x)T'(y)\,dx\,dy,\qquad
 Q=\iint S(x+y)L(x,y)^2\,dx\,dy .
\]
Use $\theta S\le B*B$ and group the representations of $x+y=b+c$ by $x-b=c-y$. By \eqref{controlnorm},
\[
 I\le\theta^{-1}\|\wt B*T\|_2\|\wt B*T'\|_2
 \le\theta^{-1}\kappa^{1/2}(tt')^{3/4}.
\]
After squaring $L$, group by the difference $w$ of the shifts. Then
\begin{align*}
 Q&=\int r_D(w)R(w)\,dw,\\
 R(w)&=\iint B(b)B(c)B(b-w)B(c+w)S(b+c)\,db\,dc .
\end{align*}
Changing $w$ to $-w$ preserves $R$ by interchanging $b,c$. Also $R\le r_B^2$. Integrating in $w$ first gives $\int R=\int_S (B*B)^2\le4K\theta^2$.

Choose a common level $V$ of $R$ and $r_B$ carrying $Q$ up to logarithms. Let the two lower heights be $p,s$ and $v=|V|_n$. Then $V$ is symmetric, $p\le4s^2$, $pv\le4K\theta^2$, and $s^3v\le\kappa$. Replacing one copy of $D$ in $r_D$ by $r_B/\delta$ gives
\begin{equation}\label{Qreplace}
 \delta Q\lesssim p\int (r_B*D)V
                 =p\int g_Dg_V .
\end{equation}
On a common level of $g_D,g_V$ the two estimates in the hypothesis apply to $D,\delta$ and $V,s$, respectively. The powers of its size sum to one. After summation the remaining factor involving $V$ is bounded by
\[
 p v^{c_2}s^{-e_2}
 \lesssim (K\theta^2)^\xi\kappa^{c_2-\xi}.
\]
Indeed multiply the bounds for $p^{1-\xi},(pv)^\xi,(s^3v)^{c_2-\xi}$ and use $2(1-\xi)-3(c_2-\xi)+e_2=0$. Finally $\theta^{2\xi-1}\lesssim (M/K)^{2\xi-1}$ since $2\xi\le1$. Substitution into $d^2M^2\lesssim IQ$ proves \eqref{masterineq}.
\end{proof}

\subsection{Two estimates for the distribution of a convolution}
If $g_D\ge\lambda$ on a set of normalized size $u$, then
\begin{equation}\label{masscube}
 \lambda u\le d,\qquad \lambda u^{1/3}\le\kappa^{1/3}d^{2/3}.
\end{equation}
Use the second bound for the first estimate in Lemma~\ref{master} and the geometric mean of the two for the second estimate. Thus $z_1=1/3$, $z_2=2/3$ and $\xi=1/2$. We obtain
\begin{equation}\label{W2}
 \delta d^{4/3}M^2\lesssim K^{1/2}\kappa^{4/3}(tt')^{3/4}.
\end{equation}

To use \eqref{W2}, suppose $g_D\ge\lambda$ on $T$. Let $m(z)=\int B(b)T(b-z)\,db$. Then $\int Dm\ge\lambda t$ by symmetry. Moreover,
\[
 \int B(c)g_D(c+z)\,dc=(r_B*D)(z)=\int B(c)g_D(c-z)\,dc\ge\lambda m(z).
\]
Hence $W(T,g_D)\ge\lambda\int Dm^2\ge\lambda^3t^2/d$. Choose a level $T'$ of $g_D$ of height $\mu$ contributing a logarithmic fraction of this bound. For this choice,
\begin{equation}\label{Wlower}
 M\gtrsim\lambda^3 t^2/(d^2\mu).
\end{equation}

For a fixed $D$ let $Z$ be the maximum of $\lambda t^{13/24}$ over nonempty $T$ with $g_D\ge\lambda>0$. Apply \eqref{Wlower} to a maximizing set. Since $6(13/24)=4-3/4$, \eqref{W2} gives
\[
 \delta Z^6\lesssim K^{1/2}\kappa^{4/3}d^{8/3}\mu^2(t')^{3/4}.
\]
Both sets are tested against the same $g_D$. Consequently
\[
 \mu^2(t')^{3/4}=(\mu(t')^{13/24})^{2/5}(\mu^3t')^{8/15}
 \le Z^{2/5}(\kappa d^2)^{8/15}.
\]
Dividing and taking the power $5/28$ shows that
\begin{equation}\label{firstlevel}
 \lambda t^{13/24}\lesssim K^{5/56}\kappa^{1/3}d^{2/3}\delta^{-5/28}.
\end{equation}

For the second application define
\[
 x=\frac{139-\sqrt{18985}}{10},\qquad y=\frac{465-3\sqrt{18985}}{64},
 \qquad e=1+5x/28.
\]
Thus $0<x,y<1$. Define $a,b$ uniquely by
\begin{equation}\label{ab}
 a=\frac58+\frac{5x}{56}+\frac{4ya}{27},\qquad
 b=\frac12+\frac13+\frac{4y(b+3/4)}{27}+1-\frac{25y}{81}-\frac38.
\end{equation}
In both equations the coefficient after collecting terms is $1-4y/27>0$.

\begin{lemma}\label{secondW}
For every admissible pair and the above $M$,
\begin{equation}\label{W9}
 \delta^e d^{4/3}M^{9/4}\lesssim K^a\kappa^b(tt')^{3/4}.
\end{equation}
\end{lemma}
\begin{proof}
For fixed $B\ne\varnothing$ let $C$ be the least constant such that
\begin{equation}\label{secondlevel}
 \lambda u^{5/9}\le C K^{4a/27}\kappa^{4(b+3/4)/27}
                     d^{56/81}\delta^{-4e/27}
\end{equation}
for all admissible pairs and all sets of normalized size $u$ on which $g_D\ge\lambda>0$. The largest allowable $\delta$ gives the strongest requirement for each $D$. There are only finitely many choices of $D\subset B-B$ and subsets of the support of $g_D$, so $0<C<\infty$.

For the first estimate in Lemma~\ref{master}, interpolate the second bound of \eqref{masscube} and \eqref{firstlevel} with weights $1-x,x$. For the second estimate interpolate the first bound of \eqref{masscube} and \eqref{secondlevel} with weights $1-y,y$. The exponents in the lemma are
\[
\begin{array}{c|ccccc}
 i & z_i&a_i&b_i&c_i&e_i\\ \hline
 1&1/3+5x/24&5x/56&1/3&2/3&5x/28\\
 2&1-4y/9&4ya/27&4y(b+3/4)/27&1-25y/81&4ye/27 .
\end{array}
\]
Substitution gives $z_1+z_2=1$ and $3c_2-2+e_2=3/8<c_2$. By \eqref{ab}, Lemma~\ref{master} yields \eqref{W9} with an extra factor $C^y$ on the right.

Use this estimate for the choices in \eqref{Wlower}. We have
\begin{align*}
 \delta^e(\lambda t^{5/9})^{27/4}
 &\lesssim C^yK^a\kappa^b d^{9/2-4/3}\mu^{9/4}(t')^{3/4}\\
 &\le C^yK^a\kappa^{b+3/4} d^{14/3}
\end{align*}
by $\mu^3t'\le\kappa d^2$. Taking the power $4/27$ gives $C\lesssim C^{4y/27}$. The implied logarithmic factor is independent of $B$ and $C$. Since $4y/27<1$ is fixed, $C\lesssim1$ and \eqref{W9} follows.
\end{proof}

\subsection{Keeping popular sums}
Let $J(B)=\int r_B^{3/2}$. If $P$ is a set satisfying $P\lesssim K(B*B)$, put $h=P*\wt B$. For $h\ge\mu>0$ on a set of normalized size $t$, we claim that
\begin{equation}\label{Hlevels}
 \mu t^{1/3}\lesssim K\kappa^{1/3}J(B)^{2/3},\qquad
 \mu t^{3/8}\lesssim K^{57/56}\kappa^{1/3}J(B)^{25/42}.
\end{equation}
Indeed $h\lesssim K(B*r_B)$. Split $r_B$ into dyadic levels. On a subset of size $\gtrsim t$ one of these levels $D$ of height $\delta$ satisfies $g_D\gtrsim\mu/(K\delta)$. The second inequality of \eqref{masscube} and $\delta^{3/2}d\le J(B)$ give the first assertion. For the other, take that inequality to power $4/5$ and \eqref{firstlevel} to power $1/5$. This gives the factor
\[
 \delta^{27/28}d^{2/3}=(\delta^{3/2}d)^{25/42}(\delta d)^{1/14}\le J(B)^{25/42}
\]
because $\int r_B\le1$. This proves \eqref{Hlevels}.

\begin{proof}[Proof of Theorem~\ref{control}]
Take $L=\lceil\log_2(2n)\rceil$ and start with $B=U$. At each stage let
\[
 P=\{s:(B*B)(s)\ge1/(100KL)\}.
\]
Retain in $B'$ the elements of $B$ with at least $3|B|/4$ partners in $B$ giving sums in $P$. The normalized mass of pairs lost to unpopular sums is at most $1/(100L)$. As long as $|B|\ge n/2$, at most $.08n/L$ elements are deleted.

Stop when $J(B)\le16J(B')$. Otherwise replace $B$ by $B'$. Even after $L$ steps the size would still exceed $n/2$, and then the term at zero gives $J(B)\gg 1/n$. Since $J(U)\le1$, there must be a stopping step before $L$ replacements for large $n$. Fix this step. Write $J=J(B)$ and $h=P*\wt B$.

Let $D$ be a nonempty level of $r_{B'}$ of height $\delta$, with $d=|D|_n$. This pair is admissible for $B$. Define
\[
 \ell_z(t)=\int B(x)B(x-z)B(t-x)\,dx,\qquad C_z=\int\ell_z(t)^2\,dt.
\]
After expansion, integration over $z$ and $t$ gives two factors of $r_B(x-y)$, where $x,y$ are the two summation variables. Hence $\int C_z\,dz=\int r_B^3\le\kappa$. For $z\in D$ and $x,x-z\in B'$ at least $|B|/2$ partners give popular sums with both elements. It follows that
\[
 \delta\ll\int \ell_z(t)P(t)P(t-z)\,dt,\qquad \delta^2\ll C_zr_P(z).
\]
On at least half of $D$, $C_z\le2\kappa/d$. Replacing either copy of $P$ in $r_P$ by $100KL(B*B)$ gives both inequalities
\[
 \int B(b)h(b\pm z)\,db\gtrsim A,\qquad A=\frac{\delta^2d}{K\kappa}.
\]
For each sign split $h$ into levels. First choose a contributing level for each shift and sign, then group the shifts according to the two levels and dyadic sizes of the two integrals with the level indicators. There are only logarithmically many possibilities for each choice. Thus there are sets $T_1,T_2$ of normalized sizes $t_i$ and lower heights $\mu_i$ and a common set of shifts of normalized size $\gtrsim d$ on which the integrals for the two signs are at least $m_i$, with $\mu_i m_i\gtrsim A$. Multiplying on this common set gives
\begin{equation}\label{popularW}
 W(T_1,T_2)/d\gtrsim A^2/(\mu_1\mu_2).
\end{equation}

First choose $D$ carrying a logarithmic fraction of $\int r_{B'}^2$. By Cauchy--Schwarz and $B'+B'\subset U+U$,
\[
 \delta^2d\gtrsim\int (B'*B')^2\gg K^{-1},\qquad
 \delta\lesssim K\kappa,
\]
where the second bound uses $\delta^3d\le\kappa$. Substitution of \eqref{popularW} in \eqref{W9} and the first bound in \eqref{Hlevels} give
\begin{align*}
 \delta^{e+9}d^{35/6}
 &\lesssim K^{a+9/2}\kappa^{b+9/2}
               \prod_{i=1}^2\mu_i^{9/4}t_i^{3/4}\\
 &\lesssim K^{a+9}\kappa^{b+6}J^3 .
\end{align*}
The left side is $(\delta^2d)^{35/6}\delta^{e-8/3}$. Since $e<8/3$, the two bounds on the level imply
\begin{equation}\label{Jlower}
 1\lesssim K^{a+35/2-e}\kappa^{b+26/3-e}J^3 .
\end{equation}

Next choose $D$ with $\delta^{3/2}d\gtrsim J(B')\gg J$. Since $\delta d\le1$, we have $d\lesssim J^{-2}$. This time use \eqref{popularW} in \eqref{W2} and the second estimate of \eqref{Hlevels}. We obtain
\begin{align*}
 J^{22/3}
 &\lesssim(\delta^{3/2}d)^6d^{-2/3}=\delta^9d^{16/3}\\
 &\lesssim K^{9/2}\kappa^{16/3}\prod_{i=1}^2\mu_i^2t_i^{3/4}
 \lesssim K^{60/7}\kappa^{20/3}J^{50/21}.
\end{align*}
Thus $J^{104/21}\lesssim K^{60/7}\kappa^{20/3}$. Eliminate $J$ in \eqref{Jlower}. The resulting exponent of $K$ after taking the appropriate power is
\[
 \frac{(a+35/2-e)104/21+180/7}{(b+26/3-e)104/21+20}=\beta_*,
\]
where the denominator is positive and the identity follows from \eqref{ab}. This proves the theorem.
\end{proof}

\section{Popular Products and Levels of Slopes}\label{levels}
Let $A\subset\R$ have size $N$. We may work along any sequence with $N\to\infty$ and $M=M(A)\le N^{1.34}$. Replacing $A$ by $-A$ if necessary, take a positive subset of size at least $(N-1)/2$. We retain the original bound $M$ on the sizes of both sets of outputs.

\subsection{One set for all levels}
Here we use ordinary counts. Write $r_{U-V}(t)$ for the number of representations of $t$ as $u-v$ with $(u,v)\in U\times V$, and use analogous notation for sums, products and ratios. Put
\[
 d^+(U)=\sup_T\frac{\sum_t r_{U-T}(t)^3}{|U||T|^2},\qquad
 d^\times(U)=\sup_T\frac{\sum_t r_{U/T}(t)^3}{|U||T|^2},
\]
where $T$ ranges over nonempty finite subsets of $\R$ and $\R^\times$, respectively. Shakan \cite[Theorem 1.10]{Shakan} gives two subsets $U,D$ of the positive set, each of at least half its size, with $d^+(U)d^\times(D)\lesssim N$. Since $d^+(U)=|U|\kappa$ in Section~\ref{add}, Theorem~\ref{control} implies
\begin{equation}\label{multcontrol}
 d^\times(D)\lesssim (M/|D|)^\beta,\qquad
 \beta=1.70174129500833984101>\beta_* .
\end{equation}
The estimate persists upon restricting $D$ to a subset of comparable size, since the numerators decrease.

For a positive set $C$ let
\[
 C_a=\{x\in C:ax\in C\},\quad r_C^\times(a)=|C_a|,\quad
 \Ex(C)=\sum_a r_C^\times(a)^2 .
\]
Fix a finite list of positive numbers $V$, independent of $N$, to be specified in Section~\ref{finishlow}. To transfer information between two nested sets we shall preserve their energies and the functions
\[
 \Phi_V(C)=\max_{j\in\Z,\ j\ge1} j\big(j^2|\{a:r_C^\times(a)\ge j\}|\big)^V .
\]

For the current $D$ of size $n$, put
\[
 P=\{z:r_{DD}(z)\ge n^2/(1000M\log^2(2n))\}.
\]
Delete from $D$ every $a$ with more than $n/10$ partners $b\in D$ such that $ab\notin P$, and call the result $B$. Stop when $\Ex(D)\le2\Ex(B)$ and $\Phi_V(D)\le2\Phi_V(B)$ for each $V$ on the list. Otherwise replace $D$ by $B$.

At each failure the product of all the tested quantities decreases by at least a factor of two. All are monotone under restriction, and the product is between $1$ and a fixed power of $N$ for nonempty sets. The number of deleted elements is at most $n/(100\log^2(2n))$, by counting all unpopular products. Consequently $O(\log N)$ steps suffice, and during these steps $n$ stays above half its original value for large $N$. Fix the resulting $D,P,B$. Write $r=r_B^\times$. Values at the reciprocal slopes $a$ and $1/a$ agree by swapping the two entries of a pair.

\subsection{A lower estimate valid on every subset of a ray}
For $r(a)>0$ put $H_a=|P\cap a^{-1}P|$. For any $Y\subset B_a$ and each $x\in Y$, both $x$ and $ax$ belong to $B$. Thus at least $.79n$ elements $b\in B$ satisfy $bx,bax\in P$. Counting by $bx$ and using Cauchy--Schwarz gives
\begin{equation}\label{subset}
 \sum_\lambda r(\lambda)r_Y^\times(\lambda)
   =\sum_t r_{BY}(t)^2\gg n^2 |Y|^2/H_a .
\end{equation}
Indeed $bx=b'x'$ is equivalent to $b/b'=x'/x$. The estimate allows the subset $Y$ to be selected after the representations of vector sums are known.

Consider a nonempty dyadic level $\Lambda=\{a:\tau\le r(a)<2\tau\}$. Put $\ell=|\Lambda|$, $E_\Lambda=\ell\tau^2$, $E=\Ex(B)$ and $K=\max(1,M^2/E_\Lambda)$. In the rest of the lower-bound argument $K$ has this meaning. Put
\begin{equation}\label{exppars}
\begin{aligned}
 p&=\log_n M-1,& e&=\log_n E-3,& \zeta&=p+e,& c&=\beta p-1,\\
 x&=\log_n(E/E_\Lambda),& y&=\log_n\tau-1-e,&
 d&=\log_n(\ell/n)=-e-x-2y .
\end{aligned}
\end{equation}
Let $H$ be a median of the $H_a$ in $\Lambda$ and put $h=\log_n(H/n)$. At least half of the rays have $H_a\le H$ and at least half have $H_a\ge H$. Each $H_a$ is positive by the partner count.

\begin{center}\small
\begin{tabular}{@{}ll@{}}
\toprule
Notation in Sections~\ref{levels}--\ref{finishlow} & Meaning\\ \midrule
$D,B,P$ & Parent set, retained set and popular products\\
$E,E_\Lambda$ & Total multiplicative energy and lower level estimate\\
$\ell,\tau$ & Number of rays and lower number of points per ray\\
$x,y$ & Loss of energy and change in points per ray on a log scale\\
$K,k$ & Ratio of available area to level size, and block length\\
$H,h$ & Median intersection size and $\log_n(H/n)$\\
$Z(z)$ & Maximum of $y-zx$ over all nonempty levels\\
\bottomrule
\end{tabular}
\end{center}

Cauchy--Schwarz gives $E\gg n^4/M$. For the other direction, order the slopes in one level and add the points $(x,ax)$, $x\in B_a$, on consecutive rays. Two fixed distinct rays give distinct sums by linear independence. Their sums lie strictly between them in angle, so distinct consecutive pairs have disjoint sets of sums. As in Solymosi \cite{Sol}, $(\ell-1)\tau^2\le M^2$. A singleton contributes at most $n^2$. Summing over levels gives $E\lesssim M^2$. Also $\ell\tau\le n^2$ and some $E_\Lambda\gtrsim E$.

For inequalities between logarithmic exponents we henceforth allow additive $o(1)$ errors, uniform over the levels. They arise from fixed constants, logarithms and rounding. Thus
\begin{equation}\label{ranges}
 \tfrac13\le p\le .34,\quad -p\le e\le 2p-1,\quad
 \zeta\ge0,\quad x\ge0,\quad y\ge-x,\quad
 \log_n K=3p-1-\zeta+x .
\end{equation}
In particular there is a level with $x=o(1)$ and $y\ge-o(1)$.

\subsection{An initial estimate for the median}
For later use we first show
\begin{equation}\label{h0}
 h\le \hot:=5p/3+c/2-d/6 .
\end{equation}
For $v,av\in P$ choose all representations $av=bx$ with $b,x\in D$. Grouping by $x/v=a/b$ gives
\[
 \frac{n^2\sum_{a\in\Lambda}H_a}{1000 M\log^2(2n)}
 \le\sum_t r_{D/P}(t)r_{\Lambda/D}(t).
\]
Let $d_0=d^\times(D)$. The right side is at most
\[
 (d_0 n M^2)^{1/3}(n\ell)^{1/2}(d_0 n\ell^2)^{1/6}
\]
by H\"older, interpolation of the $3/2$ norm between the first and third norms, and inversion of the second ratio. Using $\ell H/2\le\sum H_a$ and \eqref{multcontrol} gives $H\lesssim d_0^{1/2}M^{5/3}n^{-1}\ell^{-1/6}$, proving \eqref{h0}.

\section{Adding Points on Nearby Rays}\label{blocks}
A level will be called eligible when $y\ge3x$ up to the vanishing errors just specified. All uses of eligibility involve a fixed finite number of estimates. We first give the incidence bounds needed for the two ways in which a vector sum can be repeated.

\subsection{Two grid estimates}
In this section convolution and norms use ordinary counting measure. For a nonnegative finitely supported function $F$ on $\R$ put
\[
 r_F^\times(\lambda)=\sum_{x\ne0} F(x)F(\lambda x),\quad
 \Ex(F)=\sum_{\lambda\ne0}r_F^\times(\lambda)^2.
\]
In these ratio counts, both entries are nonzero. Convolution still uses all entries. We allow logarithmic factors in the support sizes and in the ratios of positive values of the weights.

\begin{lemma}\label{grid}
For nonnegative weights $U,V$,
\begin{equation}\label{gridfour}
 \Ex(U*V)^{1/4}\lesssim\|U\|_{4/3}\,\|V\|_{4/3}.
\end{equation}
Let $U$ be a set of size $Q$, $\|G\|_\infty\le g$ and $\|G\|_1\le g M_0$. If $\Gamma$ consists of $L$ nonzero ratios, then
\begin{equation}\label{gridrest}
 \sum_{\lambda\in\Gamma} r_{U*G}^\times(\lambda)
 \lesssim g^2\big(Q^{4/3}M_0^{5/3}\sqrt L
        +Q^{4/3}M_0^{4/3}L^{2/3}+M_0^2L\big).
\end{equation}
\end{lemma}
\begin{proof}
For \eqref{gridfour} first take indicators, and put $J=|U||V|$. We use the two grids in the proof of Rudnev and Stevens \cite[Lemma 3]{RS}. Write a nonzero ratio as $(u'+v')/(u+v)$. Its negative is the slope from $(-v,u')$ to $(u,-v')$. For fixed slope, apply Cauchy--Schwarz over the $J$ possible initial points. After summing the squares, the remaining count is at most the number of ordered collinear triples on the two grids, times $J$. The initial point differs from each of the other two.

Every line in question has at most $2\min(|U|,|V|)$ points in the union. The incidence theorem of Szemer\'edi and Trotter \cite{ST} gives $O(J^2/j^3+J/j)$ lines with at least $j\ge2$ points. Summation in dyadic ranges with weight $O(j^3)$ costs $O(J^2\log(2J))$. A repeated final point costs $O(J^2)$. This proves the indicator estimate.

For weights, $\Ex(F)^{1/4}$ on the nonzero support is the $L^4$ norm of the Fourier transform on the dual of the multiplicative group generated by the entries, with Haar probability. Indeed expansion and character orthogonality count $x_1x_2=x_3x_4$. The group is finitely generated and the same identity follows by integrating monomials on a torus and averaging the possible sign. Split the two weights into levels and use the triangle inequality. For example $\sum_s s|\{s\le U<2s\}|^{3/4}\lesssim\|U\|_{4/3}$.

For \eqref{gridrest} take levels $V,W$ of $G$ and put $D_0=|V||W|$. For $(u'+w)/(u+v)=\lambda$ join $(u,u')\in U^2$ to $(-v,-w)$. The points are distinct. Let $J$ now count lines of slopes in $\Gamma$ containing between $j$ and $2j-1$ points of the second grid. For each slope the lines are disjoint, so $J\le LD_0/j$. For $j\ge2$ we also have $J\ll D_0^2/j^3$ by Szemer\'edi and Trotter \cite{ST}, since $j\le\sqrt{D_0}$. The incidences with $U^2$ number $O(Q^{4/3}J^{2/3}+J)$. For $J\ge Q$ this absorbs the usual term $Q^2$, and for $J<Q$ one uses at most $Q$ points per line.

Multiply by $2j$. The linear term costs $O(LD_0)$. At $j=1$ the other term is $O(Q^{4/3}(LD_0)^{2/3})$. For $j\ge2$ it is at most a constant times
\[
 Q^{4/3}\min\{(LD_0)^{2/3}j^{1/3},D_0^{4/3}/j\}
 \le Q^{4/3}D_0^{5/6}\sqrt L
\]
by taking powers $3/4,1/4$. Sum the levels with their two heights. For $0<a\le1$ a level of height $s$ satisfies $s|V|^a\le gM_0^a$. This gives \eqref{gridrest}.
\end{proof}

\subsection{Selecting sums in a block}
Fix an eligible level. Put $L_n=\log(2n)$ and
\[
 k=\lceil L_n^{12}K^{16/13}\rceil .
\]
Since $\tau\le n$, \eqref{ranges} gives $3x\le y\le-e\le .34$, up to $o(1)$. Hence $x\le .114$ eventually, $\log_n\ell\ge 1+e-x>.54$ and $\log_n k\le(16/13)(.02+.114)+o(1)<.17$. Order the rays with $H_a\le H$ by slope and split them into consecutive blocks of length $k$. Discard the incomplete block. At least $\ell/4$ rays remain. Write $X_i=B_{a_i}$ and $p_i(x)=(x,a_ix)$ for the retained rays.

For each ray $l$ project the points on the other rays in its block by $\pi_l(u,v)=v-a_lu$. Let $m_l(t)$ count the points projecting to $t$. All projections are nonzero, and $m_l(t)\le k$ because each other ray supplies at most one point. For dyadic $m$ put
\[
 T_{lm}=\{t:m\le m_l(t)<2m\},\qquad
 \delta_{lm}=\frac{\sum_{t\in T_{lm}}m_l(t)}{k\tau},\qquad
 z_l=\max_m m\delta_{lm}^3 .
\]
The mass fractions sum to a number between $1-1/k$ and $2$. For $f_l=m_l*m_l$, \eqref{gridfour} gives
\begin{equation}\label{fl}
 \|r_{f_l}^\times\|_2\lesssim\|m_l\|_{4/3}^4\lesssim(k\tau)^3z_l .
\end{equation}
The last estimate follows by summing $O(m^{1/3}\delta_{lm} k\tau)$ over the levels and cubing.

Choose the alternative occurring on at least half the retained rays. If $z_l\le K^{7/13}$, choose a level of largest mass. Then $\delta_{lm}\gg L_n^{-1}$. If $z_l>K^{7/13}$, use a maximizing level in the definition of $z_l$. In that case
\[
 \delta_{lm}\ge(K^{7/13}/k)^{1/3}\gg L_n^{-4}K^{-3/13}.
\]
Choose a subfamily $\cL$ of size $\gg\ell/L_n^2$ on which $m$ is common and $\delta\le\delta_{lm}<2\delta$ for one dyadic $\delta$. This is possible by grouping the chosen levels according to $m$ and their mass fractions.

For each $l\in\cL$ count all ordered choices $(l,i,x,y)$ with $i\ne l$ in the same block, $x\in X_i$, $y\in X_l$ and $\pi_l(p_i(x))\in T_{lm}$. Call the choice an occurrence of the vector $v=p_i(x)+p_l(y)$, with designated ray $l$. There are between $\delta k\tau^2$ and $4\delta k\tau^2$ occurrences per $l$. All vectors lie in $(B+B)^2$, and the open angular sectors of different blocks are disjoint.

Let $R(v)$ count all occurrences of $v$ and $q_l(v)$ those designated by $l$. At least half of the occurrences satisfy
\begin{equation}\label{R0}
 R(v)\ge R_0=\frac{|\cL|\delta k\tau^2}{2M^2}
       \gg \frac{\delta k}{K L_n^2}\gg L_n^6 .
\end{equation}
Indeed fewer than $M^2R_0$ occurrences can fall below this bound. Of these frequent occurrences, a positive proportion either have $q_l(v)\ge2$ or have $q_l(v)=1$.

\subsection{A repeated occurrence on the designated ray}
Suppose a positive proportion have $q_l(v)\ge2$. For each such occurrence choose a companion. We have
\[
 p_i(x)+p_l(y)=p_j(x')+p_l(y'),\quad i\ne j,\quad
 (a_i-a_l)x=(a_j-a_l)x'\in T_{lm},\quad y-y'=x'-x .
\]
The inequality of the indices follows by linear independence. Here $x,y$ denote point coordinates. Let $G_l(d')$ count the ordered pairs of points on rays $i,j$ satisfying the projection equality and $x'-x=d'$. Then
\[
 \|G_l\|_1\le 2m\sum_{t\in T_{lm}}m_l(t)\ll m\delta k\tau,
 \qquad \|G_l\|_\infty\le k^2 .
\]
Indeed $d',i,j$ determine $x,x'$ uniquely. At fixed $l,y$ the number of selected occurrences is at most $(X_l*G_l)(y)$, since the two points and $y'$ recover the occurrence. It is also at most $2\delta k\tau$. From the total $\gg|\cL|\delta k\tau^2$ and $|X_l|\le2\tau$, we get $\gg|\cL|$ rays $l$ with sets $Y_l\subset X_l$ of size $\gg\tau$ on which $(X_l*G_l)(y)\gg\delta k\tau$.

Consider any level $\Lambda'$ with $\tau'\gtrsim n^2/H$. We have $\ell'\tau'\le n^2$, giving $\ell'\lesssim H$. We claim that $\sqrt{\ell'}\le\delta\tau$ for large $n$. By \eqref{ranges} and \eqref{h0}, the logarithm to base $n$ of $\delta\tau/\sqrt H$ is bounded below, up to $o(1)$, by
\[
 1+e+y-\tfrac3{13}(3p-1-\zeta+x)-\tfrac12(1+\hot).
\]
Insert $\zeta=e+p$, $d=-e-x-2y$ and use $\beta\le29/17$. The coefficient of $e$ is positive and the $x,y$ terms together are nonnegative by eligibility. At $e=-p$, $x=y=0$ the resulting expression decreases with $p$ and exceeds $.005$ at $.34$.

Use \eqref{gridrest} with $Q=|X_l|$, $g=k^2$ and $M_0=C\delta\tau$ for a sufficiently large absolute $C$, since $m\le k$. The first term dominates up to a constant by $\sqrt{\ell'}\le\delta\tau$ and $\delta\le2$. Dividing by the square of the convolution threshold gives
\begin{equation}\label{repeated}
 \sum_{\lambda\in\Lambda'}r_{Y_l}^\times(\lambda)
 \lesssim \frac{k^4\tau^{4/3}(\delta\tau)^{5/3}}{(\delta k\tau)^2}\sqrt{\ell'}
 \lesssim \tau K^{33/13}\sqrt{\ell'} .
\end{equation}
Here $k^2\delta^{-1/3}\lesssim K^{32/13+1/13}$.

\subsection{A unique occurrence on the designated ray}
Suppose instead that $\gg|\cL|\delta k\tau^2$ frequent occurrences have $q_l(v)=1$. All occurrences of the same $v$ lie in its block. Another occurrence using $l$ as the other ray can be reversed, since its projection parallel to $l$ is $\pi_l(v)\in T_{lm}$. The reversal is the unique occurrence designated by $l$. Hence at most two occurrences of $v$ use $l$.

For $l$ fixed, let $N_l(t)$ count these selected occurrences projecting to $t\in T_{lm}$. We have $N_l(t)\le4m\tau$, and they give distinct vectors by uniqueness at $l$. Each vector has at least $R_0-2$ ordered representations avoiding $l$, all counted by $f_l(t)$ because their two projections sum to $t$. No ordered representation serves two different vectors. Thus $f_l(t)\ge(R_0-2)N_l(t)$.

Retain $T'_l=\{t\in T_{lm}:N_l(t)\ge c_0m\tau\}$ for a sufficiently small absolute $c_0>0$. Since $\sum_l|T_{lm}|\le2|\cL|\delta k\tau/m$, we keep $\gg|\cL|\delta k\tau^2$ occurrences. On $T'_l$ we have $f_l(t)\gg R_0m\tau$. Set
\[
 Y_{li}=\{x\in X_i:(a_i-a_l)x\in T'_l\}
\]
for all other rays in the block. Each point participates in at most $2\tau$ choices of the point on $l$. Thus by Cauchy--Schwarz
\begin{equation}\label{smallparts}
 \sum_{l,i}|Y_{li}|\gg|\cL|\delta k\tau,\qquad
 \sum_{l,i}|Y_{li}|^2\gg|\cL|\delta^2 k\tau^2 .
\end{equation}
Two points giving a ratio $\lambda$ project to $t,\lambda t$ in $T'_l$, and at most $2m$ indices $i$ can occur at $t$, each with a unique point. Hence
\[
 \sum_i r_{Y_{li}}^\times(\lambda)\le 2m r_{T'_l}^\times(\lambda)
 \ll \frac{r_{f_l}^\times(\lambda)}{R_0^2m\tau^2}.
\]
Summing over $l$, applying \eqref{fl} and then \eqref{R0} and \eqref{smallparts}, we obtain
\begin{equation}\label{unique}
 \frac{\tau\|\sum_{l,i}r_{Y_{li}}^\times\|_2}{\sum_{l,i}|Y_{li}|^2}
 \lesssim \frac{K^2\max_{l\in\cL}z_l}{m\delta^4}.
\end{equation}
For the small $z_l$ alternative this is $\lesssim K^{33/13}$ since $\delta\gg L_n^{-1}$. For the large $z_l$ alternative, $z_l<8m\delta^3$, giving $\lesssim K^{29/13}$.

\subsection{Three estimates on one level}
Use the indexed family $\mathcal Y$ of the $Y_l$ or the $Y_{li}$, including repetitions, and put
\[
 J=\sum_{Y\in\mathcal Y}|Y|^2,\qquad
 R_*(\lambda)=\sum_{Y\in\mathcal Y}r_Y^\times(\lambda).
\]
Let $b_0$ bound the number of uses of any one ray. By \eqref{repeated}, or by \eqref{smallparts}, \eqref{unique} and Cauchy--Schwarz, we have the following bounds, where
$\tau\sum_{\lambda\in\Lambda'}R_*(\lambda)\lesssim C_*J\sqrt{\ell'}$ whenever $\tau'\gtrsim n^2/H$.
\begin{center}
\begin{tabular}{@{}lcccc@{}}
\toprule
Designated ray & $b_0$ & Lower bound on $J$ up to logs & $C_*$ & $w$\\ \midrule
Repeated & $1$ & $E_\Lambda$ & $K^{33/13}$ & 0\\
Unique, $z_l\le K^{7/13}$ & $k$ & $kE_\Lambda$ & $K^{33/13}$ & 0\\
Unique, $z_l>K^{7/13}$ & $k$ & $kE_\Lambda K^{-6/13}$ & $K^{29/13}$ & 1\\
\bottomrule
\end{tabular}
\end{center}
Every used ray has $H_a\le H$ because all the rays in each block were selected before forming $\cL$. Sum \eqref{subset} and choose one dyadic level $\Lambda'$ with
\[
 n^2 J/H\lesssim\sum_{\lambda\in\Lambda'} r(\lambda)R_*(\lambda).
\]
The sum is at most $2\tau'J$ because $\sum_\lambda R_*(\lambda)=J$. This proves $\tau'\gtrsim n^2/H$, so the table bounds the sum by $\lesssim C_*J\sqrt{E_{\Lambda'}}/\tau$. Also $\sum_a r_{B_a}^\times(\lambda)=r(\lambda)^2$, since two pairs $(x,\lambda x),(x',\lambda x')$ give one $a=x'/x$. Thus $R_*(\lambda)\le b_0r(\lambda)^2$ and the same sum is at most $8b_0E_{\Lambda'}\tau'$. Writing $\rho=66/13$, we conclude that
\begin{equation}\label{three}
 E_{\Lambda'}\gtrsim\frac{n^4\tau^2}{H^2 K^{\rho-8w/13}},\qquad
 \tau'\gtrsim\frac{n^2}H,\qquad
 E_{\Lambda'}\tau'\gtrsim\frac{n^2 E_\Lambda}{HK^{6w/13}} .
\end{equation}

\begin{proposition}\label{move}
Put
\begin{align*}
 A_0&=c+4p-1+\rho(3p-1)-(\rho+2/3)\zeta,&
 P_0&=-(p+c)/2-7\zeta/6,\\
 g(z)&=(4z-1)/3,&
 L_t(z)&=\frac{1/6+t+(z-t)(\rho+1/3)}{g(z-t)} .
\end{align*}
For every eligible level with $h\le\hot-\Delta$ there is a level $(x',y')$ satisfying, for $3\le z\le6$ and $t=0,1$,
\begin{equation}\label{moveeq}
 y'-zx'\ge P_0-(z-t)A_0+g(z-t)(y-L_t(z)x)+(2(z-t)+1)\Delta .
\end{equation}
\end{proposition}
\begin{proof}
Put $u_0=3p-1-\zeta+x$. Taking logarithms in \eqref{three}, substituting \eqref{exppars} and using $h\le\hot-\Delta$ gives
\begin{align*}
 x'&\le A_0+(\rho+1/3)x-4y/3-8wu_0/13-2\Delta,\\
 y'&\ge P_0-x/6-y/3+\max(0,x'-x-6wu_0/13)+\Delta .
\end{align*}
Bound the maximum below by $t$ times its second entry. After subtracting $zx'$ and using the first inequality, the terms in $w$ have sum $wu_0(8(z-t)-6t)/13\ge0$ in the convention of \eqref{ranges}. The other terms give \eqref{moveeq}. The proof uses \eqref{h0} separately to justify the grid estimate, so $\Delta$ may have either sign.
\end{proof}

\section{Two Bounds for the Median}\label{median}
The estimate \eqref{h0} used only one third moment and a mass bound. We now exploit the restrictions on the number of ratios at each multiplicity. Define
\[
 Z(z)=\max_{\Lambda}(y-zx).
\]
Let $V$ belong to the finite list used in Section~\ref{levels}, with $3\le V<41/8$, and suppose $Z(V)\le W$. We shall derive estimates valid for every level of $B$.

\subsection{Passing to the larger set}
Use the normalization of Section~\ref{add} with $n=|D|$. Write $\av{G}=\int G$ and put
\[
 X=\log D,\qquad \cP=\log P,\qquad \cS=X+X,\qquad D_0=\log\Lambda .
\]
The logarithms of sets are taken elementwise. Since $D_0=-D_0$ and $B\subset D$,
\[
 |D_0|_n=n^d,\quad r_X\ge n^{e+y}D_0,\quad
 |\cP|_n,\ |\cS|_n\le n^p,\quad \cP\lesssim n^p(X*X).
\]
By \eqref{multcontrol}, $\|X*T\|_3^3\lesssim n^c|T|_n^2$. By interpolation and dyadic decomposition, respectively,
\begin{equation}\label{twonorms}
 \|X*T\|_{3/2}\lesssim n^{c/6}|T|_n^{5/6},\qquad
 \|X*G\|_3\lesssim n^{c/3}\|G\|_{3/2}.
\end{equation}
The second estimate applies to nonnegative $G$ whose nonzero values have polynomial ratio, by summing the norms on their levels. These estimates hold also after reflection.

Let $V_*$ be any symmetric set of normalized size $n^f$ with $r_X\ge n^s$ on it. Define
\[
 2s+f=e-\xi,\qquad s=e+\eta .
\]
We have
\begin{equation}\label{feedback}
 \xi\ge0,\qquad \eta\le V\xi+W .
\end{equation}
Indeed $n^{3+2s+f}\le\Ex(D)\le2E$. Also
\[
 \log_n\Phi_V(B)=1+e+V(3+e)+Z(V)+o(1).
\]
For the lower bound take the threshold of a maximizing level. For the upper bound some dyadic level contains at least a logarithmic fraction of a maximizing superlevel set, and its lower height is at least half the threshold. Now use $j=\lceil n^{1+s}\rceil$ in $\Phi_V(D)$ and $\Phi_V(D)\le2\Phi_V(B)$ to get the second inequality of \eqref{feedback}.

\subsection{An integral for auxiliary differences}
For such $V_*$ let
\[
 J=\log_n\left(n^{2s}\av{(X*D_0)(X*V_*)}\right),
\]
with $J=-\infty$ if the integral vanishes. H\"older and \eqref{twonorms} give
\begin{equation}\label{J1}
 J\le 2s+c/2+2d/3+5f/6 .
\end{equation}
To obtain another bound, put $R_X=r_X*r_X$. For every set $T$ of normalized size $t$,
\begin{equation}\label{rxshift}
 \av{R_X T}\lesssim n^{c/2+e/3}t^{5/6}.
\end{equation}
In fact, split one $r_X$ into symmetric levels $U$ of size $u$ in normalized measure and height $\lambda$. Then
\[
 \av{(r_X*U)T}=\av{(X*U)(X*T)}\lesssim n^{c/2}u^{2/3}t^{5/6}.
\]
Here $\lambda u^{2/3}=(\lambda^2u)^{1/3}(\lambda u)^{1/3}\ll n^{e/3}$ since $\av{r_X^2}\le2n^e$ and $\av{r_X}=1$. Summing gives \eqref{rxshift}.

Next let $T$ be a level of $r_{V_*}$ of height $\lambda$. Use $V_*\le n^{-s}r_X$ in one factor and the third moment on $T$. This gives
\[
 \lambda t\le\av{T r_{V_*}}\le n^{-s}\av{(X*T)(X*V_*)}
       \lesssim n^{c/2-s+5f/6} t^{2/3}.
\]
Also $\lambda t\le n^{2f}$. It follows that
\[
 \lambda t^{5/6}=(\lambda t)^{3/4}(\lambda t^{1/3})^{1/4}
 \lesssim n^{41f/24+c/8-s/4}.
\]
Applying \eqref{rxshift} and summing these levels gives
$\av{R_Xr_{V_*}}\lesssim n^{5c/8+e/3+41f/24-s/4}$. Since
\[
 \av{(X*D_0)(X*V_*)}
 =\av{D_0(r_X*V_*)}
 \le n^{d/2}\av{(r_X*V_*)^2}^{1/2}
 =n^{d/2}\av{R_Xr_{V_*}}^{1/2},
\]
we have
\begin{equation}\label{J2}
 J\le 2s+d/2+5c/16+e/6+41f/48-s/8 .
\end{equation}
The last equality follows by fixing the difference of the two elements of $V_*$.

Insert $f=-e-\xi-2\eta$, $s=e+\eta$ and $d=-e-x-2y$ in \eqref{J1} and \eqref{J2}, then use \eqref{feedback}. The two bounds become
\begin{align*}
 J&\le e+(c-e)/2+W/3-2x/3-4y/3+(2V-5)\xi/6,\\
 J&\le e+5(c-e)/16+W/6-x/2-y+(8V-41)\xi/48 .
\end{align*}
With weight $\omega=(41-8V)/(8V+1)$ on the first bound and $1-\omega$ on the second, the terms in $\xi$ cancel. Thus for every admissible $V_*$,
\begin{equation}\label{Jplus}
 J\le J^+:=e+\frac{5+3\omega}{16}(c-e)+\frac{1+\omega}{6}W
 -\left(\frac12+\frac{\omega}6\right)x-\left(1+\frac{\omega}3\right)y .
\end{equation}

\begin{proposition}\label{med}
For every level, under the assumption $Z(V)\le W$, we have both estimates
\begin{align}
 \tfrac{15}2h&\le\tfrac{27}2p+\tfrac72c+J^+-\tfrac52d-e-y, \label{ordinary}\\
 \tfrac92h&\le\tfrac{26}3p+2c+J^+-\tfrac{13}6d-e-y . \label{weighted}
\end{align}
\end{proposition}
\begin{proof}
Let $F=\cP*\wt X$. On shifts $z$ of normalized mass at least $n^d/2$ in $D_0$, the median condition gives $r_{\cP}(z)\ge n^h$. Replacing either copy of $\cP$ by the upper bound involving $X*X$ gives
\[
 \av{X(b)F(b\pm z)}_b\gtrsim n^{h-p}.
\]
For each sign split $F$ into levels and select a contributing one, then select a dyadic range of the resulting integral. There are only logarithmically many choices for each selection. Thus there are two levels $T_i$ of normalized sizes $n^{t_i}$ and heights $n^{\mu_i}$, and a common set of shifts of mass $\gtrsim n^d$, on which
\[
 \av{X(b)T_1(b-z)}_b\ge n^{m_1},\quad
 \av{X(b)T_2(b+z)}_b\ge n^{m_2},\quad \mu_i+m_i\ge h-p
\]
in the exponent convention. The third moment of $F$ gives $3\mu_i+t_i\le c+2p$. Integrating the lower bounds over the common shifts and using symmetry of $D_0$ gives $\av{(X*D_0)T_i}\gtrsim n^{d+m_i}$. H\"older gives $3m_i\le c-d+2t_i$. Together these imply
\begin{equation}\label{tm}
 t_i\ge3h-5p-2c+d,\qquad
 m:=m_1+m_2\ge2(h-p)-\mu_1-\mu_2 .
\end{equation}

Put $L(x,z)=\av{D_0(w)X(x+w)X(z-w)}_w$. Multiplying on the common shifts gives
$\av{T_1(x)T_2(z)L(x,z)}_{x,z}\gtrsim n^{d+m}$.
Apply the proof of Lemma~\ref{master} with $B=X$ and $(D,\delta)=(D_0,n^{e+y})$. First restrict to a contributing level of $X*X$ of height $\theta\gtrsim n^{m-p}$. The two factors in Cauchy--Schwarz satisfy
\[
 I\lesssim \theta^{-1}n^{c/2+3(t_1+t_2)/4},
 \qquad Q\lesssim n^{J^+-e-y}.
\]
For the second inequality take the common symmetric level $V_*$ in \eqref{Qreplace}. The lower height of $R$ there is at most $4n^{2s}$, and \eqref{Jplus} applies. Thus
\[
 2d+3m+e+y\le p+c/2+3(t_1+t_2)/4+J^+ .
\]
Insert \eqref{tm} and $3\mu_i\le c+2p-t_i$. The remaining coefficient of $t_1+t_2$ on the right is $-1/4$. The lower bounds in \eqref{tm} now give \eqref{ordinary}.

For \eqref{weighted} we adapt the use of a popular difference in Zhi \cite[Lemma 4.1, (21)]{Zhi}. Keep the whole sumset in the first factor. Since $L(x,z)=0$ unless $x+z\in\cS$,
\[
 n^{2d+2m}\lesssim I Q,\qquad
 I=\av{\cS(x+z)T_1(x)T_2(z)}_{x,z},\quad Q=\av{L(x,z)^2}_{x,z}.
\]
Here $Q=\av{r_{D_0}r_X^2}$ by expansion. A symmetric level of $r_X$ carrying $Q$ and the same replacement of one $D_0$ give $Q\lesssim n^{J^+-e-y}$ up to the exponent errors. The selected $V_*$ may differ from the preceding one.

Use $T_1\le n^{-\mu_1}F$ and group by $p'-s'=b-z$ when $x=p'-b$ and $x+z=s'$. Then
\[
 I\le n^{-\mu_1}\av{(\cP*\wt{\cS})(X*\wt T_2)}.
\]
Popularity and \eqref{twonorms} imply
\[
 \|\cP*\wt{\cS}\|_3\lesssim n^p\|X*(X*\wt{\cS})\|_3
 \lesssim n^{p+c/3}\|X*\wt{\cS}\|_{3/2}\lesssim n^{11p/6+c/2}.
\]
Apply H\"older and interchange $T_1,T_2$. The geometric mean gives
\[
 \log_n I\le 11p/6+2c/3-(\mu_1+\mu_2)/2+5(t_1+t_2)/12 .
\]
Consequently
\[
 2d+4(h-p)\le11p/6+2c/3+J^+-e-y
             +3(\mu_1+\mu_2)/2+5(t_1+t_2)/12 .
\]
Substitution of $3\mu_i\le c+2p-t_i$ leaves $-(t_1+t_2)/12$. Applying \eqref{tm} proves \eqref{weighted}.
\end{proof}

\section{Completion of the Lower Bound}\label{finishlow}
We use the rational numbers
\[
 u=4.67409494282370897008,\qquad v=4.31524172551647227087 .
\]
Direct substitution gives $L_1(v)<u$, $L_0(u)<v$ and $g(u)g(v-1)>1$. By \eqref{ranges}, $Z(z)\ge0$ for fixed $z$, up to $o(1)$. Hence for $z\ge3$ a level maximizing $y-zx$ is eligible. Apply Proposition~\ref{move} with $\Delta=0$ and $(z,t)=(u,0),(v,1)$, starting at the maximizing levels for $Z(v),Z(u)$, respectively. Since $x\ge0$,
\begin{align*}
 Z(u)&\ge P_0-uA_0+g(u)Z(v),\\
 Z(v)&\ge P_0-(v-1)A_0+g(v-1)Z(u).
\end{align*}
Substitution gives
\begin{equation}\label{Wzero}
 Z(v)\le W_0:=
 \frac{(v-1+g(v-1)u)A_0-(1+g(v-1))P_0}{g(v-1)g(u)-1}.
\end{equation}
Put $W_*=(W_0-P_0+(v-1)A_0)/g(v-1)$ and $\gamma=(2v-1)/g(v-1)$.

Start with $V_0=v$. Given $Z(V_j)\le W_j$, evaluate \eqref{Jplus} with $V=V_j$, $W=W_j$. Use \eqref{ordinary} for $0\le j\le4$ and \eqref{weighted} for $j=5$. Subtract the resulting upper estimate for $h$ from $\hot$ and write the difference as $\Delta_j=a_j+b_j x+d_j y$. Explicitly,
\begin{equation}\label{steps}
 \Delta_j=\begin{cases}
 \dfrac2{15}\left(-p+c/4+5d/4+e+y-J^+\right),&0\le j\le4,\\[4pt]
 \dfrac29\left(-7p/6+c/4+17d/12+e+y-J^+\right),&j=5 .
 \end{cases}
\end{equation}
For an eligible level, apply \eqref{moveeq} at $(z,t)=(v,1)$ and use $Z(v)\le W_0$. This gives $y-L_1(v)x\le W_*-\gamma\Delta_j$. We retain $L_1(v)$ here, using its rational upper bound $u$ only in the initial comparison of the two maxima. Thus
\begin{equation}\label{UR}
 y\le U_jx+R_j,\qquad
 U_j=\frac{L_1(v)-\gamma b_j}{1+\gamma d_j},\qquad
 R_j=\frac{W_*-\gamma a_j}{1+\gamma d_j}.
\end{equation}
The denominators are positive and $U_j>3$, as checked below. A maximizing level for $Z(3)$ need not have $x=o(1)$, but a level with $x=o(1)$ exists by \eqref{ranges}, and it satisfies $y\ge-o(1)$. It is eligible, so $R_j\ge-o(1)$. The bound in \eqref{UR} therefore extends to every level with $y<3x$.

For $j<5$ we have $U_j<6$. Use \eqref{moveeq} again with $(z,t)=(U_j,0)$ and $\Delta=0$. Since $Z(U_j)\le R_j$, this proves $y\le V_{j+1}x+W_{j+1}$ on eligible levels, where
\begin{equation}\label{VW}
 V_{j+1}=L_0(U_j),\qquad
 W_{j+1}=(R_j-P_0+U_jA_0)/g(U_j).
\end{equation}
As above, $W_{j+1}\ge-o(1)$ and $V_{j+1}>3$ give the same estimate on all levels. For clarity, the coefficients $(b_j,d_j)$ in \eqref{steps} are
\[
 \frac2{15}\left(-\frac34+\frac{\omega}6,-\frac12+\frac{\omega}3\right)
 \quad\text{or}\quad
 \frac29\left(-\frac{11}{12}+\frac{\omega}6,-\frac56+\frac{\omega}3\right)
\]
in the two cases. They depend only on $V_j$ and the choice of line in \eqref{steps}. Hence $V_0,\ldots,V_5$ can be computed before choosing $D$ in Section~\ref{levels}. There are no further steps after \eqref{UR} at $j=5$, where $U_5>6$.

The quantities $R_j$ are affine in $(p,\zeta)$. The following entries are rounded down, with the last column giving $1+p$ at $R_j(p,0)=0$.
\begin{center}
\begin{tabular}{@{}rcccc@{}}
\toprule
$j$ & $V_j$ & $U_j$ & $1+\gamma d_j$ & Threshold\\ \midrule
0 &4.315241&5.448997&.890664&1.3387434793492135\\
1 &4.276854&5.443288&.891520&1.3387437276806755\\
2 &4.277095&5.443324&.891514&1.3387437322356417\\
3 &4.277093&5.443324&.891514&1.3387437322559122\\
4 &4.277093&5.443324&.891514&1.3387437322561775\\
5 &4.277093&7.403640&.680893&1.3387947137859165\\
\bottomrule
\end{tabular}
\end{center}
In particular $3<V_j<41/8$. For $R_5$ the coefficient of $p$ belongs to $(35,36)$ and that of $\zeta$ to $(-9,-8)$. These strict inequalities follow by rational arithmetic in \eqref{Wzero}--\eqref{VW}, detailed in Appendix~\ref{verify}. Since $\zeta\ge-o(1)$, $R_5(p,0)\ge-o(1)$. Therefore
\[
 \liminf (1+p)\ge 1.3387947137859165 .
\]
We have $n\gg N$, so changing the base from $n$ to $N$ costs $o(1)$. The omitted sets have $M>N^{1.34}$. This proves the lower bound of Theorem~\ref{main}.

\section{Number Fields and Two Tests on Pairs}\label{fields}
We now prove the upper bound. The notation from the lower bound will no longer be used. We construct symmetric sets of nonzero algebraic integers in fields with a real embedding. An order at a prime ideal prescribes a divisibility condition. At an infinite place we prescribe a range of logarithms of absolute values. The ranges need only hold on average over the places.

For each operation we assign a real number, called the deficit, to an ordered pair. A large deficit limits the number of possible outputs. A small deficit limits the number of possible pairs. We count a nonzero output by the first method if it has even one representation with large deficit. All other outputs can be charged to the pairs in the second count.

\subsection{The arithmetic input}
We use Yu's family of fields \cite[Theorem 2.1]{Yu}. Write $F$ for a field in the family, $r_1,r_2$ for its numbers of real and complex places, $d=r_1+2r_2$ and $n=r_1+r_2$. Along this family
\[
 d\to\infty,\qquad r_1\ge1,\qquad r_1/d\to0,\qquad
 |\disc F|^{1/d}\le D_0=62.7194 .
\]
There are $k=d/18$ designated prime ideals of norm $Q=729$, so $k/n\to1/9$. Put $\Delta=1-1/Q$. For $\xi\ne0$ in the ring of integers, let $\ord_r(\xi)$ be the exponent of the $r$th designated prime in its principal ideal. The input word $\bj=(j_1,\ldots,j_k)$ prescribes $\ord_r(\xi)=21+j_r$, where $-21\le j_r\le21$. A product word is $\bj+\bj'$ with offset $42$. For a nonzero sum we record
\[
 z_r=\min(1,\ord_r(\xi+\xi')-21),\qquad
 \min(1,j_r,j'_r)\le z_r\le1.
\]
At $z_r=1$ we require only divisibility to order $22$.

Let $v(j)=j\log Q$, $\nu_j=\one_{j<0}$ and put
\[
 \tau=22.787,\qquad c=.1021733,\qquad a=2-c,\qquad
 c_2=(1-c-c/\tau)/31 .
\]
The arrays $V_j,b_s(j)$ are specified in Appendix~\ref{data}, with $b_s(j)=0$ for $j\ge0$. Set $l(j)=V_j/30$. Take probabilities $p_j$ proportional to
\begin{equation}\label{wordlaw}
 \exp\left(-\frac{cv(j)+2c_2V_j+2c b_s(j)-.00438\nu_j}{a-2c/\tau}\right).
\end{equation}
Use every word in which letter $j$ occurs a prescribed number of times within one of $kp_j$, rounding down and then distributing the remaining positions among letters with nonzero fractional parts. With $H(p)=-\sum_jp_j\log p_j$, Stirling's formula gives $\exp(kH(p)+o(n))$ words. The total of any fixed letter function $g$ on each word is $k\E_p g+O(1)$.

The index of an ideal is its norm. Coprimality and subtraction of the next power for an exact order give the following relative densities per position, after factoring out $Q^{-21}$ for inputs and sums and $Q^{-42}$ for products,
\[
 \Delta e^{-v(j)},\qquad
 \Delta^{\one_{z<1}} e^{-v(z)},\qquad
 \Delta e^{-v(j+j')},
\]
respectively. Multiply over the positions to obtain the relative density $\rho$ of a word. Section~\ref{lattice} justifies using these ratios in weighted counts. The sum of input densities is $\exp(ni_f+o(n))$, where
\[
 i_f=(\log\Delta+H(p)-\E_p v)/9,\qquad \E_p v/9<.156 .
\]

\subsection{The finite part of the deficits}
For $-42\le t\le42$ define
\[
 a_t=\sum_{j+j'=t}e^{-V_j-V_{j'}},\qquad
 L_f(t)=-\tfrac1{31}\log a_t,\qquad Z_p=\sum_t e^{-L_f(t)}.
\]
Put $D_f(j,j')=l(j)+l(j')-L_f(j+j')$. This is nonnegative since $31L_f(j+j')\le V_j+V_{j'}$ and $V_j\ge0$. Use $D_f(\bj,\bj')$ for the sum over positions, and the same convention for other letter deficits.

Let $q_p(t)=e^{-L_f(t)}/Z_p$ and extend the probability to words by multiplication. Dividing the density by this probability and using the prescribed frequencies gives, for any representation $\mathbf r=\bj+\bj'$,
\begin{equation}\label{finiteprod}
 \rho(\mathbf r)=q_p(\mathbf r)e^{np_f-D_f(\bj,\bj')+o(n)},\qquad
 p_f=\tfrac19(\log\Delta+\log Z_p+2\E_p(l-v)).
\end{equation}
For sums put $B_s(z)=b_s(z)$ for $-21\le z\le0$ and $B_s(1)=-.26$. Define
\[
 D_{sf}(j,j')=b_s(-1)\one_{j<0,\,j'<0}+.26\one_{j>0,\,j'>0}.
\]
We have $B_s(z)\le b_s(j)+b_s(j')-D_{sf}(j,j')$. Indeed two positive letters force $z=1$. Otherwise use monotonicity of $b_s$ and the cost of at least $b_s(-1)$ for each negative letter. Let $q_s(z)=\Delta^{\one_{z<1}}e^{-v(z)-B_s(z)}/Z_s$ where $Z_s$ normalizes the sum to one. Again multiply over the positions. Then every allowable representation gives
\begin{equation}\label{finitesum}
 \rho(\bfz)\le q_s(\bfz)e^{ns_f-D_{sf}(\bj,\bj')+o(n)},\qquad
 s_f=\tfrac19(\log Z_s+2\E_p b_s).
\end{equation}

For counting product pairs the total mass of the test on one pair of letters is
\[
 \sum_{j,j'}e^{-30D_f(j,j')}=\sum_t a_t e^{30L_f(t)}=\sum_t a_t^{1/31}=Z_p.
\]
Dropping the frequency restriction thus gives at most $Z_p^k$ for the sum of the word weights. Put $m_f=(2\log\Delta+\log Z_p-2\E_p v)/9$.
For counting sum pairs take $t(j)=.31\one_{j<0}+.63\one_{j>0}$. For independent letters $j,j'$ of law $p$ put
\[
 \chi=\tfrac19\left(\log\E e^{t(j)+t(j')-\tau D_{sf}(j,j')}-2\E_p t\right).
\]
Each prescribed word has probability $e^{-kH(p)+O(1)}$. Keeping only these words in the $k$-fold expectation and using their prescribed totals of $t$ gives
\begin{equation}\label{sumwordpair}
 \sum_{\bj,\bj'}e^{-\tau D_{sf}(\bj,\bj')}\le e^{2kH(p)+n\chi+o(n)} .
\end{equation}

\subsection{The infinite places}
Use the continuous piecewise linear functions $L,w,U$ in Appendix~\ref{data}, with $L(0)=w(0)=U(-10)=0$, and set $V=15L+w$. The functions $L,V,U$ are convex. For the polynomial $\mathcal B(t)=\sum_j e^{b_j}t^j$ of that appendix let
\[
 Q_s(y)=\tau^{-1}\log\mathcal B(e^y),\qquad
 J=\int_\R e^{y-Q_s(y)}\,dy .
\]
The function $Q_s$ is convex with $0\le Q_s'\le26/\tau<1.15$. Its constant and leading terms give $Q_s(y)\ge\max(0,y)$, and the leading power $26>\tau$ gives $J<\infty$.

Take the density
\begin{equation}\label{density}
 f(x)=Z^{-1}\exp\left(-\frac{2c_2V(x)+c(2U(x)/\tau-x)}a\right)
\end{equation}
with normalizing constant $Z$. The exterior slopes give exponential decay at both ends. With $X$ of density $f$ put
\begin{equation}\label{HPS}
 \begin{aligned}
 \mu&=\E X,& H&=-\E\log f(X),\\
 P&=\log\left(2\int_\R e^{-L(x)}\,dx\right)+\E L(X),&
 S&=\log J+2\E U(X)/\tau-\mu .
 \end{aligned}
\end{equation}
Define $D_L(x,y)=(L(x)+L(y))/2-L((x+y)/2)\ge0$. For the product test on two logarithms and the sum test on two nonzero complex numbers use
\begin{align}
 K_p(x,y)&=\exp(-w(x)-w(y)-30D_L(x,y)),\label{kp}\\
 K_s(v,v')&=e^{-U(x)-U(y)}\mathcal B(|v+v'|^2),
       \qquad x=\log|v|^2,\quad y=\log|v'|^2 .\label{ks}
\end{align}
Let $I_p=\iint_{\R^2}K_p(x,y)\,dx\,dy$. Define $I_s$ by integrating \eqref{ks} over $dx\,dy$ and a uniform relative angle. With $A_j=\int_\R e^{jx-U(x)}\,dx$,
\begin{equation}\label{angle}
 I_s=\sum_j e^{b_j}\sum_{i=0}^j\binom ji^2 A_i A_{j-i}.
\end{equation}
Indeed expanding $(v+v')^j\overline{(v+v')}^j$ and integrating in the angle removes the terms with unequal powers of the phase. The exterior slopes of $U$ are less than zero on the left and greater than $26$ on the right, so all needed $A_j$ are finite. Also $I_p<\infty$ by growth of $w$ at both ends. The two inputs have a common translation in the construction. Section~\ref{smooth} will justify using the angular integral in this setting.

\subsection{The rates to be compared}
For reference we give the choice of parameters now. The logarithmic lattice density $b_F$ will be defined in Section~\ref{lattice}. The costs of the perturbations will be $p_V=.00391$ and $p_U=.01501$. Put
\begin{equation}\label{pairrates}
 \begin{aligned}
 T_p&=2\E w(X)+\log I_p+p_V+m_f-(\log\Delta)/9,\\
 T_s&=\log I_s+p_U+2i_f-(\log\Delta)/9+\chi .
 \end{aligned}
\end{equation}
We shall obtain the following logarithmic rates per place, with lower estimate for the inputs and upper estimates for the four other counts.
\begin{equation}\label{rates}
\begin{array}{@{}ll@{}}
 X_F=b_F+h+H+i_f &\text{inputs},\\
 Y_p=b_F+2h+P+p_f-d_p &\text{distinct products with large deficit},\\
 Y_{p,2}=2b_F+2h+T_p+30d_p &\text{other product pairs},\\
 Y_s=b_F+h+S+s_f-d_s &\text{distinct nonzero sums with large deficit},\\
 Y_{s,2}=2b_F+2h+T_s+\tau d_s &\text{other sum pairs}.
\end{array}
\end{equation}
Choose
\begin{equation}\label{equalize}
 \begin{aligned}
 d_p&=(P+p_f-b_F-T_p)/31,& G&=P+p_f-d_p,\\
 d_s&=(G-b_F-T_s)/\tau,& h&=S+s_f-d_s-G .
 \end{aligned}
\end{equation}
All four output rates then equal $Y_F=b_F+2h+G$. The sum threshold is negative. In both tests the division into ranges uses the sign of the deficit minus its threshold. The two rates in the pair counts include a loss of $-(\log\Delta)/9$ from relaxing the exact orders of one input.

\section{Lattice Estimates and Averaging over Units}\label{lattice}
Choose one embedding $\sigma_i$ for each infinite place and put $m_i=1$ at real places and $m_i=2$ at complex places. For $x\in\R^n$ write $T(x)=\sum_i x_i$. For $\xi\ne0$ in $F$ let $\ell_i(\xi)=m_i\log|\sigma_i(\xi)|$. Fix a vector $\beta$ with $T(\beta)=21k\log Q$. For a class $\cD$ of nonzero algebraic integers take $\beta_{\cD}=\beta$ for inputs and sums and $\beta_{\cD}=2\beta$ for products. Put
\[
 y_\xi=\ell(\xi)-\beta_{\cD},\qquad
 W_{\cD}(q,z)=\sum_{\xi\in\cD}e^{-T(y_\xi)}q(y_\xi+z)
\]
for a nonnegative measurable function $q$. The offset in $y_\xi$ will always be specified by the class. Write
\begin{equation}\label{latticedensity}
 B_F=r_2\log2+\tfrac12(d\log\pi-\log|\disc F|)+r_1\log(2/\sqrt\pi),
 \qquad b_F=B_F/n .
\end{equation}
Allocating the discriminant bound by degrees gives
\[
 b_*:=\log(2\pi/D_0)\le b_F\le\log(2\pi)
\]
since a real place contributes at least $\log(2/\sqrt{D_0})>b_*$. A subscript $*$ on a rate or parameter will indicate $b_F=b_*$. We will use $8.09<h<8.30$, verified from \eqref{equalize} in Sections~\ref{counts} and~\ref{verify} independently of the estimates below.

\begin{center}\small
\begin{tabular}{@{}ll@{}}
\toprule
Notation in Sections~\ref{fields}--\ref{counts} & Meaning\\ \midrule
$d,n,k$ & Degree, number of infinite places and number of selected primes\\
$\rho,\Delta$ & Relative density of a word and exact-order factor\\
$L,V,U,w$ & Piecewise linear functions of one logarithm\\
$f,\mu,H$ & Density of a logarithm, its mean and differential entropy\\
$K_p,K_s,I_p,I_s$ & Pair weights and their integrals\\
$h,d_p,d_s$ & Input height per place and the two deficit thresholds per place\\
$z,y_\xi$ & Common translation and logarithms after subtracting the offset\\
$X_F,Y_F$ & Exponential rates for inputs and outputs\\
\bottomrule
\end{tabular}
\end{center}

\subsection{Two Gaussian estimates}
Define probability densities
\[
 \phi_j(t)=a_j^{-1}\exp(t-e^{2t/j}),\quad
 a_1=\sqrt\pi/2,\quad a_2=1,\qquad
 \Phi(x)=\prod_i\phi_{m_i}(x_i).
\]
For a nonzero integral ideal $\ba$ let $\Norm\ba$ be its index. In $W_{\ba}$ omit zero and specify the offset as above. For a center $c'\in\R^{r_1}\times\C^{r_2}$ define
\[
 W_{\ba}^{(c')}(z)=e^{T(z)}a_1^{-r_1}
 \sum_{\xi\in\ba\setminus\{0\}}
 \exp\left(-\sum_i\left|e^{(z_i-\beta_{\cD,i})/m_i}\sigma_i(\xi)-c'_i\right|^2\right).
\]
At the origin this is $W_{\ba}(\Phi,z)$. Put
\[
 u=T(\beta_{\cD}-z)-\log\Norm\ba,\qquad
 A_0=e^{B_F+T(\beta_{\cD})}/\Norm\ba .
\]
\begin{lemma}\label{gauss}
Uniformly in the ideal, translation and center, as $n\to\infty$,
\begin{align}
 |W_{\ba}(\Phi,z)/A_0-1|&\le e^{-n} &&(u\ge7.30n),\label{large}\\
 W_{\ba}^{(c')}(z)&\le (1+o(1))A_0 &&(u\ge4.20n).\label{small}
\end{align}
\end{lemma}
\begin{proof}
As in Yu \cite[Lemma 5.1]{Yu}, scale the $i$th embedding by $e^{(z_i-\beta_{\cD,i})/m_i}$. In Euclidean measure the covolume of the resulting lattice is $2^{-r_2}\sqrt{|\disc F|}\,e^{-u}$. Poisson summation of the Gaussian including zero gives principal term $A_0$. Translation of its center changes only the phases of the other terms. Thus the relative error is at most the sum of $e^{-\pi^2\|v\|^2}$ over nonzero dual vectors $v$.

For clarity, the trace pairing identifies the unscaled dual with the inverse different times $\ba^{-1}$, after complex conjugation and multiplication by $2$ at the complex places. The field element corresponding to a nonzero dual vector has absolute norm at least $(|\disc F|\Norm\ba)^{-1}$ by inclusion of its principal ideal. The dual uses reciprocal scaling. Divide each complex squared length into two equal parts and apply the arithmetic--geometric mean inequality to all $d$ parts. We get
\begin{equation}\label{short}
 \pi^2\|v\|^2/d\ge 2^{2r_2/d}\pi^2D_0^{-2}e^{2u/d}.
\end{equation}
At $u\ge7.30n$ this is greater than $6$ eventually. Measure lengths in units of the shortest dual length. Disjoint balls of radius $1/2$ show that the shell $[j,j+1)$ has at most $(2j+3)^d$ points. Hence the sum of errors is at most $\sum_{j\ge1}(2j+3)^de^{-6dj^2}=o(e^{-n})$. The relative contribution removed at zero is the covolume divided by $\pi^{d/2}$, also $o(e^{-n})$. This proves \eqref{large}.

For $u\ge4.20n$ the right side of \eqref{short} is greater than $.334$ eventually. Take $\eps=1/500$. In a shell $[r,r+\eps)$ the angle between two different vectors is at least $\theta_r$, where
\[
 \cos\theta_r=1-\frac{1-\eps^2}{2(r+\eps)^2}.
\]
Indeed the distance is at least one and the lengths differ by at most $\eps$. Normalizing gives a spherical code. The bound of Kabatiansky and Levenshtein in the form given by Cohn and Zhao \cite[(2.6)]{CZ} bounds its size at fixed minimum angle $0<\theta<\pi/2$ by
\[
 \exp(d[(1+b)\log(1+b)-b\log b+o(1)]),\qquad
 b=(1/\sin\theta-1)/2 .
\]
For $r=1+j/500$, $0\le j<1000$, the expression without $o(1)$ in brackets at $\theta_r$ is less than $.33r^2$ by Appendix~\ref{verify}. The asymptotic error is uniform over this finite list. The sum from these shells is $o(1)$. At radii at least $3$ use the unit shells above and $\log(2j+3)/j^2\le\log(9)/9<.25$ for $j\ge3$. This tail is $o(1)$ as well. Removing zero only decreases the translated sum, proving \eqref{small}.
\end{proof}

\subsection{Exact orders}
Impose exact orders by inclusion--exclusion. Passing to one higher power at every designated prime costs at most $k\log Q$ in $u$. If \eqref{large} holds throughout, the relative error for a word of density $\rho$ is at most $e^{-n}((1+1/Q)/\Delta)^k=o(1)$. Hence
\begin{equation}\label{exactword}
 W_{\cD}(\Phi,z)=(1+o(1))e^{B_F}\rho .
\end{equation}
We use \eqref{small} only with divisibility conditions.

Put $u_n=n^{2/3}$ and $m_0=\E_\Phi T$. Differentiating the gamma integral gives
\[
 m_0=r_1(-\gamma_{\rm E}/2-\log2)-r_2\gamma_{\rm E},
 \quad \Var_\Phi T=O(n),
\]
where $.57<\gamma_{\rm E}<.58$ is Euler's constant. In particular $m_0/n\to-\gamma_{\rm E}$. For input words and total shifts $m_0-nh+O(u_n)$ the limiting lower bound for $u/n$ throughout the expansion is at least
$8.09+.57-.156-.733>7.30$, since $(\log Q)/9<.733$. For product words and total shifts $m_0-2nh+O(u_n)$ double the terms $8.09$ and $.156$. The order sum is fixed by the two input words. For sums any shift with total at most $-8.1n$ suffices. The largest imposed order is $22$ even after inclusion--exclusion and $8.1-.733>7.30$.

\subsection{Unfolding the average}
By Dirichlet's unit theorem the logarithms of units form a full lattice in $T=0$. Integrate $z=z_0+T(z)\mathbf1/n$ using Haar probability on the quotient of this hyperplane by the unit lattice and Lebesgue measure in $T(z)$. For a unit-invariant class and an interval $I$, unfolding gives
\begin{equation}\label{unfold}
 \int_{T(z)\in I} W_{\cD}(q,z)\,dz
 =\sum_{\cO} c_{\cO}\int_{T(x)\in I+t_{\cO}}q(x)\,dx,\qquad
 t_{\cO}=T(y_\xi)\quad(\xi\in\cO).
\end{equation}
Here $\cO$ ranges over unit orbits. Indeed translates of a fundamental domain by the logarithms of units cover the hyperplane with multiplicity the number of roots of unity. The factor $c_{\cO}$ is $e^{-t_{\cO}}$ times a positive constant from this multiplicity, the covolume and the Jacobian of the height coordinate. It is independent of $q,I$. For $W_{\cD}(q,2z)$ replace $I$ by $2I$ and multiply the right side by $1/2$, since doubling preserves Haar probability on the torus. All unfoldings use nonnegative integrands.

For an input word take $j=1$ and for a product word take $j=2$. For each fixed $B>0$,
\begin{equation}\label{band}
 \sum_{|t_{\cO}-jnh|\le Bu_n}c_{\cO}\ll_B u_n e^{B_F}\rho .
\end{equation}
Use \eqref{unfold} with $\Phi$ and the interval centered at $m_0-jnh$ of half-width $(B+1)u_n$. Each indicated orbit has probability at least $.99$ eventually by Chebyshev's inequality. Now use \eqref{exactword}. No bound on the regulator is required.

\section{Angular Integration with a Common Translation}\label{smooth}
Two algebraic integers translated by the same $z$ do not acquire independent arguments at a complex place. To integrate a relative argument we randomly displace the second input. We estimate the loss in the logarithm of the pair weight before summing. After summation, the displaced point has a Gaussian density to which \eqref{small} applies uniformly in its direction.

\subsection{A one-dimensional estimate}
Let $Z_0$ have density $\pi^{-1}e^{-|z|^2}$ on $\C$. For $0<\eps\le.275$ put
\[
 W=1+\eps Z_0,\qquad N=-\log|W|^2,\qquad R=\eps^2|Z_0|^2,\qquad s=\eps^2 .
\]
The variable $R$ is exponential of mean $s$. By the circular mean formula the conditional mean of $\log|W|^2$ given $R$ equals $\log^+R$. In particular
\begin{equation}\label{drift}
 0\le\omega_\eps=-\E N\le\E(R-1)_+=se^{-1/s}.
\end{equation}
For a convex Lipschitz function $F_1$ put
\[
 A_\eps(F_1,x)=\E[F_1(x+N)-F_1(x)-NF'_{1,+}(x)] .
\]
Let $dF_1'$ denote the positive measure of increase of its right derivative.

\begin{lemma}\label{hinge}
If $g>0$ is log-concave and $\log g$ is Lipschitz with constant $b_0\le.95$, then
\begin{equation}\label{cost}
 \int_\R g(x)A_\eps(F_1,x)\,dx
 \le B(s,b_0)\int_\R g(r)\,dF_1'(r),
\end{equation}
where
\begin{equation}\label{Bformula}
\begin{aligned}
 B(s,b_0)={}&s+\left(\frac{1+b_0}{2}\right)^2
      \left(\sum_{i=2}^{11} i!\,s^i+20\cdot12!\,s^{12}\right)\\
 &+\frac{13}{s}(e^{-.95/s}+e^{-1/s})+2s^2e^{-1/s}.
\end{aligned}
\end{equation}
\end{lemma}
\begin{proof}
Integrating the derivative expresses the nonnegative remainder as an integral of the remainders for $(x-r)_+$ against $dF_1'(r)$. At $r$ take a supporting slope $b$ of $\log g$. Then $|b|\le b_0$ and $g(x)\le g(r)e^{b(x-r)}$. For fixed $N$ the remainder for $(x-r)_+$ is supported between $r$ and $r-N$. Integration gives the upper bound
\[
 g(r)\frac{e^{-bN}-1+bN}{b^2},
\]
with value $g(r)N^2/2$ at $b=0$.

Conditionally on $R$, the circular mean of the quotient is
\[
 \frac{\max(1,R)^b-1-b\log^+R}{b^2}
 +\max(1,R)^b\sum_{j\ge1}
 \left(\binom b j/b\right)^2\min(R,1/R)^j .
\]
For $R<1$ expand $(1+z)^b$ on the circle $|z|=\sqrt R$ and integrate its squared modulus. For $R>1$ first factor out $R^b$ and use the reciprocal circle. The exceptional radius has probability zero. The first term vanishes for $R<1$. For $R>1$ it is at most $R(R-1)^2/2$ by Taylor's formula, giving expectation $(s^2+3s^3)e^{-1/s}\le2s^2e^{-1/s}$.

The unsigned coefficient before squaring is bounded by
\[
 \prod_{i=2}^j\left(1-\frac{1-b_0}{i}\right)
 \le e^{.05}j^{-.05}.
\]
For $j\ge2$ it is also at most $(1+b_0)/2$ by retaining the first factor. On $R\le.95$ use this second bound, keep $R$ with coefficient one and majorize $\sum_{j\ge12}R^j$ by $20R^{12}$. The moments $\E R^i=i!\,s^i$ give the first line of \eqref{Bformula}.

On $.95<R<1$ use density at most $s^{-1}e^{-.95/s}$ and integrate $R^j$. For $R>1$ substitute $R=e^t$ and use $(1+b)t-(e^t-1)/s\le0$. Before the coefficient, the two parts together cost at most $(e^{-.95/s}+e^{-1/s})/(js)$. Now $e^{.1}\sum_{j\ge1}j^{-1.1}\le11e^{.1}<13$. These bounds give \eqref{Bformula}, also at $b=0$ by a limit and Fatou's lemma. Integrating in $r$ proves \eqref{cost}.
\end{proof}

\subsection{Local choices and changes in the weights}
At each complex place replace $v'$ by $v'/W$. Its logarithm $x'=\log|v'|^2$ becomes $x'+N$. For products take $\eps=.157$. For sums put
\[
 \eps_0=.09,\qquad \eps_1=.275,\qquad
 u(x)=.79|x+2.8|-5,\qquad \Psi(x)=\log(1+e^{u(x)}).
\]
Given $x'$, draw $j\in\{0,1\}$ with probabilities $\pi_j(x')=\exp(ju(x')-\Psi(x'))$ and take $\eps=\eps_j$. Multiply the perturbed sum weight by $\pi_j(x'+N)/\pi_j(x')$. This ratio will allow the probabilities to be summed at the displaced coordinate.

For $X$ of density $f$ define
\[
 a_p(x)=A_{.157}(V,x),\qquad
 a_s(x)=\sum_{j=0}^1\pi_j(x)A_{\eps_j}(U+\Psi,x).
\]
Both functions are bounded by the Lipschitz bounds and the finite absolute first moments of $N$. By Lemma~\ref{hinge} and the finite estimates of Appendix~\ref{verify},
\begin{equation}\label{allow}
 \E\pi_0(X)<.49,\quad
 \E a_p(X)+10^{-10}<p_V,\quad
 \E a_s(X)+10^{-5}<p_U .
\end{equation}
In particular the mean log scale for sums exceeds $\log\sqrt{.09\cdot.275}>\log .157$.

For products the log weight is $30L((x+x')/2)-V(x)-V(x')$. Use a tangent lower bound on $L$ and the definition of $A_\eps$ on $V$. Since $|L'|<.2$, $|V'|<3$ and $\omega_{.157}<10^{-16}$, the expected change in the log weight is at least $-a_p(x')-10^{-10}$. At a knot use a one-sided supporting slope.

For sums the non-polynomial part depending on the displaced coordinate has log change equal to that of $-U-\Psi+ju$. Use a supporting affine function for $ju$. If $v+v'\ne0$, convexity of $\log\mathcal B(e^y)$ gives the following lower bound on the change of the logarithm of the polynomial,
\begin{equation}\label{logangle}
 \alpha_0\left(\log\left|1+\frac{\eps_jv}{v+v'}Z_0\right|^2-\log|W|^2\right),
\end{equation}
where $\alpha_0$ is its derivative at $y=\log|v+v'|^2$ and $0\le\alpha_0\le26$. This follows by writing $v+v'/W=(vW+v')/W$. The first logarithm has nonnegative mean by the circular mean formula. If $v+v'=0$ the change is nonnegative because the polynomial has positive coefficients. By \eqref{drift}, $\omega_{\eps_j}<1.5\cdot10^{-7}$. The linear terms and \eqref{logangle} together lose at most $(27+2\cdot.79+26)1.5\cdot10^{-7}<10^{-5}$ in the mean. Thus the expected lower bound is at least $-a_s(x')-10^{-5}$.

The random lower bounds just used have uniformly bounded variance. For the term $\log|1+tZ_0|^2$ subtract $2\log\max(1,|t|)$. The resulting normalized modulus has a uniform Gaussian upper tail and probability $O(r^2)$ of being below $r<1/2$. For $|t|\ge1$ use bounded density, and for $0<|t|<1$ the density on that disk is at most $e^{-1/(4|t|^2)}/(\pi|t|^2)$. The case $t=0$ is constant. This proves a bounded second moment after subtraction. The constants subtracted for the two possible labels differ by at most $2\log(.275/.09)$, so mixing the labels also gives bounded variance. All other terms are bounded in absolute value by a constant times $|N|$.

\subsection{A region of high probability}
Let $\cA$ consist of $x\in\R^n$ for which the sums over the coordinates of each of the functions
\[
 x,\quad L(x),\quad w(x),\quad U(x),\quad a_p(x),\quad a_s(x),\quad \pi_0(x)
\]
differ by at most $u_n$ from their respective expectations under $f^{\otimes n}$. Also require $\sum_{i\ {\rm real}}|x_i|\le r_1\E|X|+u_n$. These conditions have joint probability $1-o(1)$ by Chebyshev's inequality. Use translations in
\[
 \cZ=\{z:|T(z)-n(\mu-h)|\le4u_n\}
\]
with the measure of Section~\ref{lattice}. For two inputs put $x=y_\xi+z$, $x'=y_{\xi'}+z$ and, at complex places,
\[
 v_i=e^{(z_i-\beta_i)/2}\sigma_i(\xi),\qquad
 v_i'=e^{(z_i-\beta_i)/2}\sigma_i(\xi').
\]
Thus $x_i=\log|v_i|^2$ and $x_i'=\log|v_i'|^2$. Write $K_n$ for the product of the local weights for one of the two tests. At real places use $K_p(x_i,x_i')$ for products and $e^{-|x_i|-|x_i'|}$ for sums.

Displace the second coordinate independently at every complex place as above. At a real place take $N=-Y$ with $Y$ of density $\phi_1$, independently. The real places cost $o(n)$ in expected absolute log change by Lipschitz continuity and $r_1=o(n)$. Put $t_i=x_i'+N_i$ and impose the event
\begin{equation}\label{event}
 \mathcal H=\left\{T(t)+2\sum_{i\ {\rm complex}}\log\eps_i
             \ge n(\mu+2\log .157-10^{-6})\right\},
\end{equation}
where $\eps_i$ denotes the scale used at place $i$. Uniformly for $x'\in\cA$, this event has probability $1-o(1)$. Indeed the conditional mean on the left is at least
$n(\mu+2\log .157-1.5\cdot10^{-7})-O(u_n)-o(n)$ by the condition on $\pi_0$ and \eqref{drift}. The variance is $O(n)$.

Let $K_n'$ include the changes of probability for sums. With $(\star,p_\star)=(p,p_V)$ or $(s,p_U)$, we have
\begin{equation}\label{lowerperturb}
 K_n\le e^{np_\star+o(n)}\E[K_n'\one_{\mathcal H}]
 \qquad (x'\in\cA).
\end{equation}
In fact the sum of the independent lower bounds for the changes in log weight has mean at least $-np_\star-o(n)$ by \eqref{allow}, and variance $O(n)$. With probability $1-o(1)$ it is within $u_n$ of its mean and $\mathcal H$ holds. Exponentiating on this event gives \eqref{lowerperturb} uniformly in the first input.

\subsection{Summing the displaced input}
At a complex place write $v'/W=e^{t/2}e^{i\theta}$. Its density against $dt\,d\theta/(2\pi)$ is
\begin{equation}\label{jacobian}
 \eps^{-2} e^{x'-t}\exp(-|e^{-t/2}v'-e^{i\theta}|^2/\eps^2).
\end{equation}
Indeed $W=e^{-t/2}v'e^{-i\theta}$ has area factor $e^{x'-t}/2$. At a real place $t$ has density $\phi_1(x'-t)$.

Fix the two words, the common translation $z\in\cZ$ and the first input. Sum \eqref{lowerperturb} over the second input with $x'\in\cA$, with weight $e^{-T(y_{\xi'})}$. For sums and fixed labels, each drawing probability $\pi_j(x_i')$ cancels the denominator in $\pi_j(t_i)/\pi_j(x_i')$. Only the factor $\pi_j(t_i)$ remains, outside the lattice sum. For products there are no such factors.

At fixed $t,\theta$ and scales satisfying \eqref{event}, discard the restriction $x'\in\cA$ and keep only the required divisibility of $\xi'$. This enlarges the lattice sum to all nonzero elements of the ideal $\ba$ with prescribed prime powers $21+j'_r$. Multiplying \eqref{jacobian} by $e^{-y_{\xi',i}}$ gives prefactor $e^{z_i-t_i-2\log\eps_i}$. At real places the prefactor is $a_1^{-1}e^{z_i-t_i}$. The resulting sum of weighted densities is bounded by $W_{\ba}^{(c')}(z')$, with
\[
 (z_i',c_i')=
 \begin{cases}
 (z_i-t_i-2\log\eps_i,e^{i\theta_i}/\eps_i),&i\ {\rm complex},\\
 (z_i-t_i,0),&i\ {\rm real}.
 \end{cases}
\]
The exponent in the Gaussian is the negative sum of the squared distances from these centers after scaling. Its height satisfies
\begin{align*}
 u/n
 &=\frac{-T(z)+T(t)+2\sum_{i\ {\rm complex}}\log\eps_i-\sum_r v(j'_r)}n\\
 &\ge h-.156+2\log .157-10^{-6}-o(1)>4.20 .
\end{align*}
Thus \eqref{small} gives the upper bound $\exp(B_F-\sum_r v(j'_r)+o(n))$ independently of the directions and labels.

We can now remove \eqref{event} by positivity. Summing the products of the remaining label probabilities at $t$ gives one. Integrating the perturbed local weights over $t$ and the uniform angles gives a function $G_\star(x)$ depending only on the logarithms of the first input, since the angular integral removes the phases. We have proved
\begin{equation}\label{displaced}
 \sum_{\substack{\xi'\ {\rm of\ word}\ \bj'\\x'\in\cA}}e^{-T(y_{\xi'})}K_n
 \le \exp\left(np_\star+B_F-\sum_r v(j'_r)+o(n)\right)G_\star(x).
\end{equation}
By \eqref{kp} and \eqref{angle},
\[
 \int_{\R^n}G_p=I_p^n,\qquad
 \int_{\R^n}G_s=I_s^{r_2}4^{r_1}=I_s^n e^{o(n)} .
\]
This is the angular averaging needed for the common translation.

\section{Input and Output Counts}\label{counts}
For $z\in\cZ$ let $A_z$ consist of all nonzero algebraic integers of the prescribed input words with $x=y_\xi+z\in\cA$. For fixed $F,z$ the condition on $\sum U(x_i)$ bounds every $x_i$ since $U$ is bounded below and grows at both ends. Thus $A_z$ is finite. Adding the logarithm of a unit to $z$ corresponds to multiplying each input by the inverse unit. At complex places the two scaled inputs undergo the same rotation, preserving the sum weight. Thus all counts and weighted pair sums used below are well defined on the quotient. Representatives in a bounded fundamental domain also give finite integrals for each field.

\subsection{Counting inputs}
The typical region has high probability under $f^{\otimes n}$. To compare the numbers of lattice points, we need to control the orbits that lie in the tails under the reference density $\Phi$.

Fix an input word of density $\rho$. Let $q=\one_{\cA}f^{\otimes n}$ and
\[
 g_0(s)=\Prob_\Phi(|T-m_0-s|\le u_n).
\]
The function $g_0$ is log-concave by Pr\'ekopa's marginal theorem, as stated by Saumard and Wellner \cite[Theorem 3.3]{SW}, since $\Phi$ is log-concave and the interval constraint is convex in the variables and $s$. By the variance bound, $g_0(0)>.99$ and $g_0(\pm3u_n)<.01$ eventually. Put $s=t_{\cO}-nh$ and let $P_{\cO}$ be the mass of $q$ in the translated interval in \eqref{unfold} for $\cZ$. Then
\begin{equation}\label{compare}
 g_0(s)\le 2P_{\cO}+\frac{g_0(s-3u_n)+g_0(s+3u_n)}{90}.
\end{equation}
For $|s|\le3u_n$ the interval contains $|T-n\mu|\le u_n$, so $P_{\cO}\ge.98$ eventually. For $s>3u_n$ concavity of $\log g_0$ gives $g_0(s)/g_0(s-3u_n)\le g_0(3u_n)/g_0(0)<1/90$, and reflection treats the other tail.

Multiply \eqref{compare} by $c_{\cO}$ and sum. The three reference integrals for $\Phi$ have half-width $u_n$ and centers $m_0-nh$ and $m_0-nh\pm3u_n$. By \eqref{exactword} each is $(2+o(1))u_ne^{B_F}\rho$. Thus
$\int_{\cZ}W_{\cD}(q,z)\,dz\gg u_ne^{B_F}\rho$.
On $\cA$ we have $T(y_\xi)=nh+O(u_n)$ and $\log f^{\otimes n}(x)=-nH+O(u_n)$ by \eqref{density}. Each summand is at most $e^{-n(h+H)+o(n)}$. Summing the words proves
\begin{equation}\label{inputs}
 \int_{\cZ}|A_z|\,dz\ge e^{nX_F-o(n)} .
\end{equation}

\subsection{The two deficits and the exceptional pairs}
For $\xi,\xi'\in A_z$ define
\begin{equation}\label{deficits}
\begin{aligned}
 D_p&=D_f(\bj,\bj')+\sum_i D_L(x_i,x_i'),\\
 D_s&=D_{sf}(\bj,\bj')+
 \frac1\tau\sum_{i\ {\rm complex}}
 [U(x_i)+U(x_i')-\log\mathcal B(|v_i+v_i'|^2)] .
\end{aligned}
\end{equation}
The second expression is defined even for a zero sum. In either test the pairs with $D_\star<nd_\star$ are counted here. A distinct nonzero output with any representation above or at the threshold is counted separately below.

For fixed words, multiply \eqref{displaced} by $e^{-T(y_\xi)}$, sum over the first input and integrate over $\cZ$. All first-input orbits have $|t_{\cO}-nh|\le5u_n$. Use \eqref{unfold} on $G_\star$, enlarging the integral in each such orbit to the whole space, and apply \eqref{band}. The integrated count with weights $e^{-T(y_\xi)-T(y_{\xi'})}K_n$ is at most
\begin{equation}\label{integrated}
 \exp\left(np_\star+2B_F+k\log\Delta-\sum_r(v(j_r)+v(j'_r))+o(n)\right)I_\star^n .
\end{equation}
There is one factor $\Delta^k$ because exact orders were kept only for the first input.

For products include $e^{-30D_f(\bj,\bj')}$ and sum the words with total extra weight at most $Z_p^k$. For each pair with $D_p<nd_p$ the weighted summand is at least
\[
 \exp(-2nh-2n\E w(X)-30nd_p-o(n)).
\]
This follows from \eqref{kp}, \eqref{deficits} and the condition on $\sum w(x_i)$. Dividing \eqref{integrated}, summed with the extra weights, by this lower estimate gives the integrated upper bound $e^{nY_{p,2}+o(n)}$ by \eqref{pairrates}.

For sums use $e^{-\tau D_{sf}(\bj,\bj')}$ and \eqref{sumwordpair}. Each pair with $D_s<nd_s$ has weighted summand at least $e^{-2nh-\tau nd_s-o(n)}$, since the sum of absolute logarithms at real places is $o(n)$. This gives the integrated upper bound $e^{nY_{s,2}+o(n)}$. These two counts use the same $z$ throughout.

\subsection{Distinct products}
For a product the translated logarithms are $x+x'$, with offset $2\beta$ and translation $2z$. Take
\[
 q(y)=\one_{\{|T(y)-2n\mu|\le2u_n\}}
  \left(2\int_\R e^{-L(t)}\,dt\right)^{-n}
  \exp\left(-\sum_i L(y_i/2)\right).
\]
This function has integral at most one. Its contributing orbits satisfy $|t_{\cO}-2nh|\le10u_n$. By \eqref{unfold} and \eqref{band}, for a product word of density $\rho$,
$\int_{\cZ} W_{\cD}(q,2z)\,dz\ll u_ne^{B_F}\rho$.
A product with a representation of deficit $D_p\ge nd_p$ contributes at least
\[
 \exp(-n(2h+P)+nd_p-D_f(\bj,\bj')-o(n)).
\]
Indeed $\sum_i L((x_i+x_i')/2)=n\E L(X)-\sum_i D_L(x_i,x_i')+O(u_n)$. The finite deficit cancels the corresponding factor in \eqref{finiteprod}. Explicitly, multiplying each qualifying summand by $\rho^{-1}q_p(\mathbf r)$ gives a lower bound independent of the representation. Integrate and sum $q_p(\mathbf r)$ over distinct words. Their total is at most one, giving an integrated upper bound $e^{nY_p+o(n)}$ for the number of these products.

\subsection{Distinct nonzero sums}
For a nonzero sum take $y=y_{\xi+\xi'}+z$. Then $e^{y_i}=|v_i+v_i'|^2$ at the complex places. At real places $y_i^+\le\log2+|x_i|+|x_i'|$. Since $Q_s(0)<4$, $0\le Q_s'\le1.15$ and the total real contribution of $|U(x_i)|+|U(x'_i)|$ is $o(n)$, a qualifying representation $D_s\ge nd_s$ gives
\begin{equation}\label{sumdef}
 T(y)\le\sum_i Q_s(y_i)\le
 2n\E U(X)/\tau-nd_s+D_{sf}(\bj,\bj')+o(n).
\end{equation}
In particular $t_{\cO}=T(y)-T(z)\le100n$ eventually by $D_{sf}\le k b_s(-1)$ and Appendix~\ref{verify}.

Put $j(y)=e^{y-Q_s(y)}/J$ on $\R$. In $W_{\cD}(j^{\otimes n},z)$ each such sum contributes at least
\[
 \exp(-n(h+S)+nd_s-D_{sf}(\bj,\bj')-o(n)),
\]
since the factor $e^{T(y)}$ cancels $e^{-T(y_{\xi+\xi'})}$ up to $e^{T(z)}$. Here cancellation in the sum can make $T(y)$ very negative. We bound the integral over all orbits with $t_{\cO}\le100n$ by comparison with a longer reference interval.

Let $U_0$ have density $j$. The variable $e^{U_0}$ has density $e^{-Q_s(\log t)}/J$ on $t>0$ and stochastically dominates an exponential variable of rate $30$. For $0<t\le.2$ its distribution function is at most $t/J\le1-e^{-30t}$ by $J>.3$ and concavity of the latter function. For $t\ge.2$ integrate from $t$ to $t+1$ to get a tail at least
\[
 e^{-4-1.15\log(t+1)}/J\ge e^{-30t}.
\]
Here $J<1$ and $30t-4-1.15\log(t+1)$ is positive and increasing on this range. If $Y_i$ has density $\phi_{m_i}$, then $e^{Y_i}$ is exponential of mean one at a complex place. At a real place it has density $2e^{-t^2}/\sqrt\pi$ on $t>0$, with hazard rate at least $2/\sqrt\pi$ by $(t+v)^2\ge t^2+v^2$ for $t,v\ge0$. Thus $U_0$ stochastically dominates $Y_i-\log30$ in both cases.

Couple the variables independently across the coordinates. Let $F_0$ be the distribution function of $T$ under $\Phi$. Since $h-\mu-\log30>8.1$, the mass of $j^{\otimes n}$ on the shifted interval of \eqref{unfold} is at most $F_0(t)$ for $t=t_{\cO}-8.1n$ eventually. The same marginal theorem of Pr\'ekopa, as given by Saumard and Wellner \cite[Theorem 3.3]{SW}, gives log-concavity of $F_0$. For $t\le100n$,
\[
 \frac{F_0(t-200n)}{F_0(t)}
 \le \frac{F_0(-100n)}{F_0(100n)}<\frac12
\]
eventually by the variance estimate. Thus twice the reference mass on $[t-200n,t]$ suffices. Apply \eqref{unfold} and \eqref{exactword} on $[-208.1n,-8.1n]$. For each sum word this bounds the required integral by $O(ne^{B_F}\rho)$. As for products, multiply by $q_s(\bfz)/\rho$ and use \eqref{finitesum} to remove the dependence on the representing words. Summing the probabilities over distinct words gives the integrated upper bound $e^{nY_s+o(n)}$.

\subsection{One translation for all counts}
Write $N_z=|A_z|$ and $U_z=|(A_z+A_z)\setminus\{0\}|+|A_zA_z|$. Every nonzero output left out of the distinct-output counts has a representation among the exceptional pairs. Equations \eqref{rates}, \eqref{equalize} and \eqref{inputs} and the preceding four estimates give
\[
 \int_{\cZ}N_z\,dz\ge e^{nX_F-o(n)},\qquad
 \int_{\cZ}U_z\,dz\le e^{nY_F+o(n)} .
\]
The measure of $\cZ$ is $8u_n$. Take twice the ratio of the integral of $e^{nX_F}+e^{n(X_F-Y_F)}U_z$ to the integral of $N_z$. This positive factor is at most $e^{o(n)}$, and for some $z$ we have
\[
 e^{nX_F}+e^{n(X_F-Y_F)}U_z\le e^{o(n)}N_z .
\]
Thus $\log N_z\ge nX_F-o(n)$ and $\log U_z\le\log N_z+n(Y_F-X_F)+o(n)$, even when the selected input count is larger than its average by an exponential factor.

To locate the largest quotient, let $t=b_F-b_*\in[0,\log D_0]$. By \eqref{equalize},
\[
 G=G_*+t/31,\qquad h=h_*+\zeta t,\qquad \zeta=(30/\tau-1)/31\in(0,.013).
\]
Thus $X_F=X_*+(1+\zeta)t$ and $Y_F=Y_*+(1+2\zeta+1/31)t$. Appendix~\ref{verify} gives $X_*>9.68$ and
\begin{equation}\label{finalrate}
 1.89778852591831\le Y_*/X_*\le1.89778853924397 .
\end{equation}
The ratio of the coefficients of $t$ is less than $1.05$, so $Y_F/X_F$ is largest at $b_*$. Also $Y_F-X_F>0$ throughout. The bounds for $h$, for the height in \eqref{displaced} and for the reference interval for sums follow by evaluating affine functions of $t$ at the two endpoints as in Appendix~\ref{verify}. We conclude that
\[
 \limsup\frac{\log U_z}{\log N_z}\le Y_*/X_*<1.897789 .
\]
Choose a real embedding of $F$. All input conditions are invariant under $\xi\mapsto-\xi$, so the positive half $A$ in this embedding has size $N_z/2$. Also $A-A\subset A_z+A_z$ after embedding. Consequently
\[
 2|A+A|+|A-A|+|AA|\le3U_z+1<|A|^{1.897789}
\]
eventually, with $|A|\to\infty$. This proves the upper bound and completes the proof of Theorem~\ref{main}.

\subsection{Choice of the density}
The formula for $f$ can be motivated by fixing the two perturbation costs temporarily. Substitute \eqref{equalize} into $(2-c)X_F-Y_F$. The terms depending on the input density are
\[
 (2-c)H-\E\{2c_2V(X)+c(2U(X)/\tau-X)\}.
\]
The nonnegativity of relative entropy with respect to \eqref{density} shows that this expression is maximized at that density. The perturbation costs for this choice require the separate estimates in \eqref{allow}. Our argument uses only the explicit data below and proves no optimality assertion for the construction.

\clearpage
\appendix
\setlength{\parskip}{0pt plus .5pt}
\setlength{\abovedisplayskip}{6pt plus 1pt minus 1pt}
\setlength{\belowdisplayskip}{6pt plus 1pt minus 1pt}
\section{Data for the Construction}\label{data}
All entries below are integers. The indicated scales give the exact rational parameters. Positions in each list are read from left to right on successive lines.

\subsection{The finite places}
The list of $10^4 V_j$ is indexed by $-21\le j\le21$ in increasing order.

\begin{center}\small\ttfamily
\begin{tabular}{@{}r@{\hspace{1em}}r@{\hspace{1em}}r@{\hspace{1em}}r@{\hspace{1em}}r@{\hspace{1em}}r@{\hspace{1em}}r@{}}
3884987&3680716&3477775&3275866&3074973&2875154&2676466\\
2478989&2282822&2088082&1894909&1703472&1513975&1326674\\
1141894&960061&781750&607779&439388&278611&129308\\
0&107435&228989&357920&491781&629269&769598\\
912248&1056847&1203124&1350866&1499909&1650119&1801387\\
1953622&2106752&2260720&2415485&2571027&2727358&2884542\\
3042808\\
\end{tabular}
\end{center}
The list of $10^4 b_s(j)$ is indexed by $-21\le j\le-1$. Put $b_s(j)=0$ for $j\ge0$.
\begin{center}\small\ttfamily
\begin{tabular}{@{}r@{\hspace{1em}}r@{\hspace{1em}}r@{\hspace{1em}}r@{\hspace{1em}}r@{\hspace{1em}}r@{\hspace{1em}}r@{}}
1595402&1518498&1441639&1364816&1288028&1211276&1134563\\
1057892&981265&904687&828163&751698&675300&598976\\
522739&446603&370587&294720&219044&143628&68605\\
\end{tabular}
\end{center}

\subsection{Functions at the infinite places}
On successive intervals use the listed slopes, continuing the first and last slopes to infinity on their respective sides. Impose continuity and the stated value at the anchor. The functions $L,w$ have anchor $L(0)=w(0)=0$. Their common knots multiplied by $4$ are
\begin{center}\small\ttfamily
\begin{tabular}{@{}r@{\hspace{1em}}r@{\hspace{1em}}r@{\hspace{1em}}r@{\hspace{1em}}r@{\hspace{1em}}r@{\hspace{1em}}r@{\hspace{1em}}r@{\hspace{1em}}r@{\hspace{1em}}r@{}}
-1280&-280&-220&-180&-140&-112&-88&-72&-60&-48\\
-40&-36&-32&-28&-24&-22&-20&-18&-16&-14\\
-12&-10&-8&-6&-4&-3&-2&-1&0&2\\
4&6&8&10&12&14&16&20&24&28\\
32&36&44&48&56&64&72&92&120&160\\
220&1280\\
\end{tabular}
\end{center}
The slopes of $L$ multiplied by $10^4$ are
\begin{center}\small\ttfamily
\begin{tabular}{@{}r@{\hspace{1em}}r@{\hspace{1em}}r@{\hspace{1em}}r@{\hspace{1em}}r@{\hspace{1em}}r@{\hspace{1em}}r@{\hspace{1em}}r@{\hspace{1em}}r@{}}
-1401&-1385&-1359&-1314&-1265&-1208&-1143&-1086&-1009\\
-913&-840&-784&-705&-601&-498&-440&-352&-258\\
-151&-33&93&223&353&480&576&613&670\\
705&778&858&925&985&1038&1084&1128&1157\\
1211&1270&1316&1359&1386&1437&1479&1505&1548\\
1570&1618&1677&1732&1769&1778\\
\end{tabular}
\end{center}
The slopes of $w$ multiplied by $10^4$ are
\begin{center}\small\ttfamily
\begin{tabular}{@{}r@{\hspace{1em}}r@{\hspace{1em}}r@{\hspace{1em}}r@{\hspace{1em}}r@{\hspace{1em}}r@{\hspace{1em}}r@{\hspace{1em}}r@{\hspace{1em}}r@{}}
-832&-898&-723&-770&-750&-774&-786&-805&-846\\
-891&-922&-943&-965&-959&-921&-870&-800&-700\\
-559&-378&-156&102&376&716&933&948&1008\\
1034&1074&1108&1123&1127&1124&1117&1108&1101\\
1083&1063&1047&1032&1022&1007&993&987&977\\
972&974&967&992&1163&1032\\
\end{tabular}
\end{center}
\newpage
The function $U$ has anchor $U(-10)=0$. Its knots multiplied by $16$ are
\begin{center}\small\ttfamily
\begin{tabular}{@{}r@{\hspace{1em}}r@{\hspace{1em}}r@{\hspace{1em}}r@{\hspace{1em}}r@{\hspace{1em}}r@{\hspace{1em}}r@{\hspace{1em}}r@{\hspace{1em}}r@{\hspace{1em}}r@{}}
-1920&-1120&-720&-448&-288&-224&-192&-176&-160&-144\\
-128&-120&-112&-104&-96&-92&-88&-84&-80&-76\\
-72&-68&-64&-60&-56&-52&-48&-46&-44&-42\\
-40&-38&-36&-34&-32&-30&-28&-26&-24&-22\\
-20&-18&-16&-14&-12&-10&-8&-6&-4&-2\\
0&8&16&32&48&64&96&160&256&352\\
576&960&1600\\
\end{tabular}
\end{center}
The slopes of $U$ multiplied by $10^4$ are
\begin{center}\small\ttfamily
\begin{tabular}{@{}r@{\hspace{1em}}r@{\hspace{1em}}r@{\hspace{1em}}r@{\hspace{1em}}r@{\hspace{1em}}r@{\hspace{1em}}r@{\hspace{1em}}r@{}}
-1181&-1176&-1142&-1094&-1042&-1006&-931&-851\\
-588&40&1235&2781&5527&10178&15218&19250\\
23706&28496&33671&39166&45182&51868&59424&67691\\
76941&87462&96316&102502&108952&115757&123080&131053\\
139628&148538&157619&166719&176580&188144&201810&216231\\
229097&238841&245548&249903&252785&254751&256191&257204\\
257960&258538&259500&260286&260812&261088&261192&261267\\
261334&261387&261427&261467&261488&261489\\
\end{tabular}
\end{center}

\subsection{The angular polynomial}
These are all the nonzero terms of $\mathcal B(t)=\sum_j e^{b_j}t^j$.
\begin{center}
\begin{tabular}{@{}r*{6}{r}@{}}
\toprule
$j$&0&1&3&4&5&6\\
$1000b_j$&0&13122&24981&22828&34490&30894\\ \midrule
$j$&7&8&12&17&18&26\\
$1000b_j$&40592&46062&58022&67995&70223&81182\\
\bottomrule
\end{tabular}
\end{center}

\section{Verification of the Numerical Inequalities}\label{verify}
The two finite computations use only the constants in this paper. We give the details of the error bounds so that the calculations can be reproduced with other implementations.

\subsection{The lower endpoint}
All operations through the formula for $\beta_*$ in Section~\ref{add} take place in $\Q(\sqrt{18985})$. Store a number as a pair of rationals and compare opposite signs by squaring the two terms separately. In Lemma~\ref{master} the rows $(z_i,a_i,b_i,c_i,e_i)$ give the five exponents, in the order $\delta,d,M,K,\kappa$ of \eqref{masterineq}, by
\[
 (1+e_1,2-c_1,3-2\xi,1-\xi+a_1+a_2,1/2+b_1+b_2+c_2-\xi).
\]
The check substitutes the two interpolations directly, tests the restrictions on the weights, and checks the elimination of $J$. In particular $0<\beta-\beta_*<10^{-20}$.

The remaining calculation is rational. One can check the iteration independently of \eqref{steps} by evaluating \eqref{J1} and \eqref{J2} at $\xi=0$, $\eta=W_j$, and taking the indicated convex combination. This gives $J^+$ since the shared coefficient of $\xi$ after substitution cancels. Use the right side of \eqref{ordinary} or \eqref{weighted} divided by its coefficient of $h$ as $\widehat h$. From \eqref{three} with $w=0$ compute
\[
 \begin{aligned}
 x'&=3+e-[4+2(1+e+y)-2(1+\widehat h)-\rho(3p-1-\zeta+x)],\\
 y'&=-\widehat h-e+x'-x,\qquad D(x,y)=y'-vx'-W_0 .
 \end{aligned}
\]
These expressions evaluate the affine lower estimate for $y'-vx'-W_0$ with $t=1$. Accordingly $D(0,1)-D(0,0)=g(v-1)(1+\gamma d_j)>0$. Dividing $D(0,0)-D(1,0)$ and $-D(0,0)$ by this positive difference gives exactly $U_j$ and $R_j$ in \eqref{UR}. This uses $L_1(v)$ as written there.

For each step evaluate at $(p,\zeta)=(0,0),(1,0),(0,1)$ to recover the coefficients of $R_j$. These are substitutions into affine expressions. For $j<5$ the coefficient of $p$ lies in $(26,27)$, the coefficient of $\zeta$ in $(-7,-6)$ and the denominator in \eqref{UR} in $(.89,.90)$. For $j=5$ the corresponding intervals are $(35,36)$, $(-9,-8)$ and $(.68,.69)$. The zero of $R_5(p,0)$ gives
\[
 1.3387947137859165<1+p<1.3387947137859166.
\]
The program also checks the two slope inequalities used in \eqref{Wzero}, the margins in the grid estimate, and the coefficients in \eqref{ordinary} and \eqref{weighted}.

\subsection{Arithmetic for the construction}
Use rational arithmetic for knots, slopes and subdivisions. Other interval endpoints are integer multiples of $2^{-280}$. For each operation take the floor of the lower endpoint and the ceiling of the upper endpoint in these units. Products use all four endpoint products, and reciprocals are taken only on intervals separated from zero. Integer square roots with one unit added at the upper end give square root enclosures.

For a positive exponential argument reduce by repeated halving to $[0,1/8]$. Through degree $64$ use the positive Taylor series. Its remainder is at most $2/(8^{65}65!)<2^{-280}$. Square back with outward rounding. Use reciprocals for negative arguments, or $[0,2^{-280}]$ below $-224$ since $(5/2)^{224}>2^{280}$. For logs reduce by powers of two to $1\le t\le2$ and set $z=(t-1)/(t+1)$. Use
\[
 \log t=2\sum_{j=0}^{107}\frac{z^{2j+1}}{2j+1}+R,\qquad
 0\le R\le3\cdot3^{-217}<2^{-280}.
\]
This also computes $\log2$. Use Machin's formula $\pi=16\arctan(1/5)-4\arctan(1/239)$ with $90$ terms of the alternating series and an error at most the next term for each arctangent. These rules suffice for the following checks.

For \eqref{short} the limiting coefficients at $u/n=7.30,4.20$ are $2\pi^2e^{u/n}/D_0^2$, greater than $6$ and $.33462838$, respectively. The maximum of the $1000$ code exponents divided by $r^2$ is below $.325944$. For the letter sums enumerate all $43^2$ pairs and allowed truncated orders. To compute $L_f(t)$, subtract the minimum of $V_j+V_{t-j}$ before exponentiating its negative and restore that minimum after taking the logarithm. This keeps the sum inside the logarithm at least one. The finite calculations give
\[
\begin{array}{cc}
 .155196<\E_p v/9<.155197 & .050913<i_f<.050914\\
 -.026072<p_f<-.026071 & .810358<s_f<.810359\\
 -.130705<m_f<-.130704 & -.030642<\chi<-.030641 .
\end{array}
\]

\subsection{One- and two-dimensional integrals}
For an affine $g$ of slope $b\ne0$ on $[x,y]$ the zeroth and first moments of $e^g$ are
\[
 M_0=\frac{e^{g(y)}-e^{g(x)}}{b},\qquad
 M_1=\frac{ye^{g(y)}-xe^{g(x)}-M_0}{b}.
\]
Use the constant integral and midpoint if $b=0$, and limits on exterior intervals. Apply these formulas on the combined list of knots for \eqref{density} and \eqref{HPS}. For $H$ use $H=\log Z-\E\log(Zf(X))$. Direct comparison of slopes gives convexity of $L,V,U$, log-concavity of $f$ and $|(\log f)'|\le.16$. The maximum of $f$ at the knots is less than $.048$, which bounds it everywhere. Use the same integrals with $g(x)=jx-U(x)$ for $0\le j\le26$ in \eqref{angle}.

For $I_p$ restrict first to $[-320,320]^2$. On each rectangle $[x_0,x_1]\times[y_0,y_1]$ of the common subdivision for $V,L$ put $t=x+y$. The allowed $x$ interval is
\[
 [a(t),b(t)]=[\max(x_0,t-y_1),\min(x_1,t-y_0)].
\]
Split the $t$ interval at all corner sums and at all interior values $t=2r$ with $r$ a knot of $L$. On each part the endpoints are affine and
$\varphi(t,x)=30L(t/2)-V(x)-V(t-x)$ has constant $x$ slope $d'=V'(y)-V'(x)$. The inner integral is
\[
 \begin{cases}
 [e^{\varphi(t,b(t))}-e^{\varphi(t,a(t))}]/d',& d'\ne0,\\
 (b(t)-a(t))e^{\varphi(t,a(t))},& d'=0.
 \end{cases}
\]
Integrate in $t$ by the preceding moment formulas. There are $5084$ pieces when one keeps only rectangles on or above the diagonal by index. Doubling off-diagonal rectangles gives total area $640^2$. Since $D_L\ge0$, the omitted integral is at most
\[
 2\int_{|x|>320}e^{-w(x)}\,dx\int_\R e^{-w(y)}\,dy<3.2\cdot10^{-9}.
\]

For $J$ put $g(y)=e^{y-Q_s(y)}$. Using the constant and leading terms of the polynomial,
\[
 g(y)\le\min(e^y,e^{-b_{26}/\tau-(26/\tau-1)y})
 \le e^{-b_{26}/26}<.045 .
\]
Since $g''=g((1-Q_s')^2-Q_s'')$ and $g'$ vanishes at both ends, integration gives
$\int|g''|\le2\int gQ_s''\le2(.045)(26/\tau)$.
Use the trapezoidal rule on $[-20,2]$ with spacing $1/256$. Integrating the linear interpolation error on each interval bounds the total error by $\int|g''|/(8\cdot256^2)$. The left tail is between zero and $e^{-20}$. With $\lambda=26/\tau-1$ the right tail lies between
\[
 g(2)/\lambda\quad\text{and}\quad e^{-b_{26}/\tau-2\lambda}/\lambda .
\]
For the lower estimate, divide the polynomial by its leading term. This ratio decreases on the positive axis, so $g(y)\ge g(2)e^{-\lambda(y-2)}$ for $y\ge2$.

\subsection{Verification of the perturbation costs}
For the product estimate \eqref{cost} gives
\[
 \E a_p(X)\le B(.157^2,.16)\sum_x f(x)[V'_+(x)-V'_-(x)]<.003909 ,
\]
summing over the knots. For sums put $x_0=-2.8$, $b=.79$, $t=|x-x_0|$ and
\[
 l(t)=(1+e^{bt-5})^{-1},\qquad r(t)=(1+e^{5+bt})^{-1},
 \qquad B_j=B(\eps_j^2,.95).
\]
Then $\pi_0(x)=l(t)$ is log-concave. The other probability $\pi_1(x)$ is the maximum of the two log-concave functions $(1+e^{5\pm b(x-x_0)})^{-1}$. Bound it by their sum $1-l(t)+r(t)$. Each of these three functions has logarithm with Lipschitz constant at most $.79$. After multiplying each by $f$, apply \eqref{cost} separately since $.16+.79=.95$. This gives
\[
 \E a_s(X)\le\int_\R f(x)w_0(t)\,d(U+\Psi)'(x),
 \qquad w_0(t)=B_0l(t)+B_1(1-l(t)+r(t)).
\]
The jumps of $U'$ give less than $.012899$. The jump of $\Psi'$ at $x_0$ is $2b(1-l(0))$, contributing less than $.000005$. On either open half-axis the remaining measure is $-b\,dl(t)$ in the outward coordinate.

Partition $[0,24]$ into intervals $[a,d]$ of length $1/64$ and midpoint $m$. The sum of the two densities is at most $F_m=e^{.16/128}(f(x_0+m)+f(x_0-m))$. For each interval use the bound
\[
 F_m[B_0l(a)+B_1(1-l(d)+r(a))]b(l(a)-l(d)).
\]
Add $2(.048)(B_0+2B_1)bl(24)$ for the two tails. The continuous contribution is less than $.002090$. Also $\E\pi_0(X)\le\sum_m F_m l(a)/64+l(24)<.490$. Together with the allowances of $10^{-10}$ and $10^{-5}$ this proves \eqref{allow}.

\subsection{Final enclosures}
All displayed interval endpoints in this table have been rounded outwards. The calculation of the quotient uses $2+(G_*-b_*-2H-2i_f)/X_*$ to preserve cancellation of the terms in $h_*$.
\begin{center}\small
\begin{tabular}{@{}lrr@{}}
\toprule
Quantity & Lower endpoint & Upper endpoint\\ \midrule
$\mu$ & $-4.856413$ & $-4.856412$\\
$\E U(X)$ & 87.686305 & 87.686306\\
$H$ & 3.836232 & 3.836233\\
$P$ & 4.531470 & 4.531471\\
$J$ & .312005700 & .312006095\\
$S$ &11.387848 &11.387850\\
$I_p$ &168.633765900 &168.633765904\\
$I_s$ &4716648.637129 &4716648.637130\\
$T_p$ &6.142599 &6.142600\\
$T_s$ &15.452957 &15.452958\\
$d_{p,*}$ &.0214062588 &.0214062589\\
$d_{s,*}$ &$-.3803998053$ &$-.3803998051$\\
$h_*$ &8.094613 &8.094615\\
$X_*$ &9.680965 &9.680968\\
$Y_*$ &18.372425 &18.372429\\
$Y_*/X_*$ &1.89778852591831 &1.89778853924397\\
\bottomrule
\end{tabular}
\end{center}
At both endpoints of $0\le t=b_F-b_*\le\log D_0$, the formulas for $h$ and $d_s=d_{s,*}+(1/31-1)t/\tau$ give
\[
 \begin{gathered}
 8.09<h<8.30,\qquad -1<d_s<0,\qquad h-\mu-\log30>8.1,\\
 h+2\log .157-.156001>4.20,\qquad
 h-\mu+2\E U(X)/\tau-d_s+6.8605/9<100.
 \end{gathered}
\]
These are affine tests in $t$. The last one, with $b_s(-1)=6.8605$, gives the orbit cutoff used after \eqref{sumdef}.

\subsection{Reproducing the checks}
The supplementary archive contains the integer lists of Appendix~\ref{data}. The lower check uses exact rational and quadratic arithmetic. The upper check uses the rational and integer interval operations specified above. Neither check uses a search for parameters or a third-party package.

The two checks together took $15.273$ seconds of elapsed wall time on a Linux x86-64 system with CPython 3.12.16, an Intel Xeon Platinum 8573C processor and $9.7$ GiB of memory available. The recorded output is in \texttt{verified.txt}. These checks establish the finite inequalities used in the proof. The general incidence, lattice and probabilistic arguments are proved in the text.

\section*{AI-Use Statement}
The authors devised the overall mathematical ideas and reduction strategy, designed and developed the proofs, and directed the search for the upper-bound construction. ChatGPT assisted in reviewing the literature, checking the mathematical arguments, writing the verification programs, and drafting the manuscript. The authors are completely responsible for the content of the paper.

\end{document}